\documentclass[11pt,letterpaper]{amsart}
\usepackage[T1]{fontenc}
\usepackage{lmodern}
\usepackage{amsmath,amssymb,amsthm}
\usepackage[margin=1in,top=.97in,bottom=.97in]{geometry}
\usepackage[expansion=false]{microtype}
\usepackage{tikz}
\usetikzlibrary{arrows.meta}
\usepackage[hidelinks,hypertexnames=false]{hyperref}
\hypersetup{pdftitle={A sharp endpoint Kakeya-Nikodym estimate for eigenfunctions},
            pdfauthor={Qian Sijie}}
\numberwithin{equation}{section}
\newtheorem{theorem}{Theorem}[section]
\newtheorem{proposition}[theorem]{Proposition}
\newtheorem{lemma}{Lemma}[section]
\newtheorem{corollary}[theorem]{Corollary}
\theoremstyle{definition}
\newtheorem{definition}{Definition}[section]
\newcommand{\e}{\varepsilon}
\newcommand{\R}{\mathbb R}
\newcommand{\KN}[1]{\mathrm{KN}(#1)}
\newcommand{\ind}{\mathbf 1}
\newcommand{\br}[1]{\langle #1\rangle}
\newcommand{\F}{\mathcal F}
\DeclareMathOperator{\dist}{dist}
\DeclareMathOperator{\supp}{supp}
\allowdisplaybreaks[1]
\title[A sharp endpoint Kakeya--Nikodym estimate]{A sharp endpoint Kakeya--Nikodym\\ estimate for eigenfunctions}
\author{Qian Sijie}
\address{The Graduate School of China Academy of Engineering Physics,
Beijing 100088, P.~R.~China}
\email{qiansijie22@gscaep.ac.cn}
\date{}
\begin{document}

\begin{abstract}
We prove a sharp endpoint form of the Blair--Sogge Kakeya--Nikodym
estimate for eigenfunctions on compact Riemannian manifolds $(M,g)$
of dimension $n\ge3$ without boundary. If $-\Delta_g e_\lambda=\lambda^2e_\lambda$,
$\lambda\ge1$, then for every $\e>0$,
\[
 \|e_\lambda\|_{L^{p_{\mathrm{KN}}}(M)}
 \lesssim_\e \lambda^\e
 \|e_\lambda\|_{L^2(M)}^{n/(n+2)}
 \|e_\lambda\|_{\KN{\lambda}}^{2/(n+2)},
 \qquad p_{\mathrm{KN}}=\frac{2(n+2)}n .
\]
Here $\|\cdot\|_{\KN{\lambda}}$ is $\lambda^{(n-1)/4}$ times the
largest $L^2$ norm on a $\lambda^{-1/2}$-tube about a unit geodesic
segment. For $2\le p\le\infty$ we interpolate with $L^2$ and
Sogge's global and localized estimates. The resulting powers of
$\lambda$ and the tube norm are jointly sharp.
As a corollary of the endpoint estimate and Hou's tube bound, we
obtain improved $L^p$ bounds for Hecke--Maass forms on certain
compact arithmetic quotients of $\mathbb H^3$.
For $w=|e_\lambda|^{4/n}$, our endpoint bound can also be viewed as a
refinement of Liu--Xi's geodesic analogue of the Carbery--Iliopoulou--Wang
estimate of Mizohata--Takeuchi type. We lower the exponent in the tube
average from $(n+1)/2$ for general weights to the sharp value $n/2$.
\end{abstract}

\maketitle
\pagestyle{plain}

\section{Introduction and main results}\label{sec:intro}
Let $(M,g)$ be a smooth compact Riemannian manifold of dimension
$n\ge2$ without boundary, and let $e_\lambda$ be an eigenfunction
of the Laplace--Beltrami operator,
$-\Delta_g e_\lambda=\lambda^2 e_\lambda$, $\lambda\ge1$.
We study how the concentration of $e_\lambda$ along geodesics
affects the growth of its $L^p$ norms.

Applying Sogge's spectral cluster estimates \cite{Sogge1988} to a
single eigenfunction gives
\begin{equation}\label{eq:sogge}
 \|e_\lambda\|_{L^p(M)}\lesssim\lambda^{\sigma(p)}
          \|e_\lambda\|_{L^2(M)},\qquad 2\le p\le\infty ,
\end{equation}
where
\[
 \sigma(p)=
 \begin{cases}
 \frac{n-1}{2}(\frac12-\frac1p),&2\le p\le p_c,\\
 \frac{n-1}{2}-\frac np,&p_c\le p\le\infty,
 \end{cases}
 \qquad p_c=\frac{2(n+1)}{n-1}.
\]
For $2<p<p_c$ we ask how much \eqref{eq:sogge} improves when
little $L^2$ mass lies in any one geodesic tube. Let $\Pi$ be the
set of unit-length geodesic segments in $M$ and let $\mathcal N_R(A)$
denote the closed $R$-neighborhood of $A$. For $\gamma\in\Pi$ and $c>0$ write
$T=\mathcal N_{\lambda^{-1/2}}(\gamma)$ and
$cT=\mathcal N_{c\lambda^{-1/2}}(\gamma)$.
The averaged Kakeya--Nikodym norm of Blair--Sogge \cite{BS2017MKN} is
\begin{equation}\label{eq:KN}
 \|f\|_{\KN{\lambda}}=\lambda^{(n-1)/4}\sup_T\|f\|_{L^2(T)}.
\end{equation}
A covering of $M$ by $O(\lambda^{(n-1)/2})$ such tubes gives
\begin{equation}\label{eq:average}
 \|f\|_2\lesssim\|f\|_{\KN{\lambda}}\le\lambda^{(n-1)/4}\|f\|_2 .
\end{equation}

Write $p_{\mathrm{KN}}=2(n+2)/n$ and $\gamma(p)=p_c/p-1$.
Applied to eigenfunctions, the quasimode estimate of
Blair--Sogge \cite{BS2017MKN} gives
\begin{equation}\label{eq:parameters}
 \|e_\lambda\|_p\lesssim\lambda^{\sigma(p)}
 \|e_\lambda\|_2^{1-\gamma(p)}
 \big(\lambda^{-(n-1)/4}\|e_\lambda\|_{\KN{\lambda}}\big)^{\gamma(p)},
 \qquad p_{\mathrm{KN}}<p<p_c .
\end{equation}
By \eqref{eq:average} this recovers \eqref{eq:sogge}. For $2<p<p_c$
and any sequence of eigenfunctions with $\lambda\to\infty$,
\[
 \|e_\lambda\|_{\KN{\lambda}}=o\big(\lambda^{(n-1)/4}\|e_\lambda\|_2\big)
 \quad\Longleftrightarrow\quad
 \|e_\lambda\|_p=o\big(\lambda^{\sigma(p)}\|e_\lambda\|_2\big).
\]
This is due to Sogge \cite{Sogge2011} for $n=2$ (cf.\ Bourgain
\cite{Bourgain2009}) and Blair--Sogge \cite{BS2015high} for $n\ge3$.

We sharpen the Blair--Sogge estimate \eqref{eq:parameters} by reaching
the lower endpoint $p_{\mathrm{KN}}$ with the optimal power $2/(n+2)$
of the tube norm, up to a factor of $\lambda^\e$.

\begin{theorem}\label{th:main}
Let $n\ge3$ and $p_{\mathrm{KN}}=2(n+2)/n$. For any eigenfunction
$e_\lambda$ and $\e>0$,
\begin{equation}\label{eq:main}
 \|e_\lambda\|_{L^{p_{\mathrm{KN}}}(M)}
 \lesssim_\e \lambda^\e
 \|e_\lambda\|_{L^2(M)}^{n/(n+2)}
 \|e_\lambda\|_{\KN{\lambda}}^{2/(n+2)} .
\end{equation}
\end{theorem}

For $n=2$, Blair--Sogge \cite{BS2017MKN} proved \eqref{eq:main} with
$(\log\lambda)^{1/2}$ in place of $\lambda^\e$ for $\lambda\ge2$.

Interpolating \eqref{eq:main} with $L^2$ and with \eqref{eq:sogge}
at $p_c$ gives Kakeya--Nikodym estimates for $2\le p\le p_c$.
More generally, for $2\le p\le\infty$ we consider estimates of the form
\begin{equation}\label{eq:family}
 \|e_\lambda\|_p\lesssim_\e
 \lambda^{\alpha+\e}\|e_\lambda\|_2^{1-\beta}
 \big(\lambda^{-(n-1)/4}\|e_\lambda\|_{\KN{\lambda}}\big)^\beta ,
 \qquad (\alpha,\beta)\in\R^2 ,
\end{equation}
for every $\e>0$ on every closed Riemannian $n$-manifold.
If the largest fraction of the $L^2$ mass in a single tube decays
as a power of $\lambda$, increasing $\beta$ can offset an increase
in $\alpha$. We therefore make the following definition.

\begin{definition}[Joint sharpness]\label{def:joint-sharpness}
Fix $p$. Suppose \eqref{eq:family} holds for each pair in a set
$\mathcal A$. We call these pairs \emph{jointly sharp} if every other
estimate of the form \eqref{eq:family} either fails or follows from
a single estimate in $\mathcal A$ by \eqref{eq:average}. No estimate
in $\mathcal A$ may follow in this way from another.
\end{definition}

Our next result determines all jointly sharp pairs in
\eqref{eq:family} for the full range $2\le p\le\infty$.

\begin{theorem}\label{th:powers}
Fix $2\le p\le\infty$. The largest $\beta$ for which
\eqref{eq:family} holds with $\alpha=\sigma(p)$ is
\begin{equation}\label{eq:joint}
 \beta(p)=
 \begin{cases}
  1-2/p,                 &2\le p\le p_{\mathrm{KN}},\\
  (n-1)\gamma(p),        &p_{\mathrm{KN}}\le p\le p_c,\\
  0,                     &p_c\le p\le\infty .
 \end{cases}
\end{equation}
\begin{enumerate}
\item[\textup{(i)}] If $p\le p_{\mathrm{KN}}$ or $n=2$, the unique
jointly sharp pair is $(\sigma(p),\beta(p))$.
\item[\textup{(ii)}] If $p>p_{\mathrm{KN}}$ and $n\ge3$, the jointly
sharp pairs form the line segment
\begin{equation}\label{eq:lower}
 \alpha=\sigma(p)+\frac{\beta-\beta(p)}4,\qquad
 \beta(p)\le\beta\le 1-\frac2p .
\end{equation}
\end{enumerate}
\end{theorem}

For $n\ge3$ we improve the power of the KN norm obtained from the
Blair--Sogge estimate \eqref{eq:parameters} by a factor of $n-1$
throughout $2<p<p_c$, up to $\lambda^\e$ (see Figure~\ref{fig:exponents}).
For $p_{\mathrm{KN}}<p<p_c$ the power increases from $\gamma(p)$
to $(n-1)\gamma(p)$, and for $2<p\le p_{\mathrm{KN}}$ from
$(1-2/p)/(n-1)$ to $1-2/p$.

To see why \textup{(i)} gives a single pair and \textup{(ii)} a
line segment, fix the rate of tube concentration. For
$0\le\eta\le(n-1)/4$, \eqref{eq:family} gives
\[
 \lambda^{-(n-1)/4}\|e_\lambda\|_{\KN{\lambda}}
 \sim\lambda^{-\eta}\|e_\lambda\|_2
 \quad\Longrightarrow\quad
 \|e_\lambda\|_p
 \lesssim_\e \lambda^{\alpha-\eta\beta+\e}\|e_\lambda\|_2.
\]
For $2\le p\le p_{\mathrm{KN}}$, the pair $(\sigma(p),\beta(p))$
minimizes $\alpha-\eta\beta$ for every $\eta$. Indeed, the examples
in Section~\ref{sec:sharp} give
$\alpha\ge\sigma(p)$ and $\alpha-\tfrac{n-1}4\beta\ge0$. Hence
\[
 \alpha-\eta\beta
 =\left(1-\frac{4\eta}{n-1}\right)\alpha
 +\frac{4\eta}{n-1}\left(\alpha-\frac{n-1}4\beta\right)
 \ge \sigma(p)-\eta\beta(p).
\]
Here $\sigma(p)=\tfrac{n-1}4\beta(p)$. If $0<\eta<(n-1)/4$, both
coefficients are positive, so equality forces
$(\alpha,\beta)=(\sigma(p),\beta(p))$.

For $p>p_{\mathrm{KN}}$ we have $\beta(p)<1-2/p$. Since
$\sigma(p)-\beta(p)/4=(n-1)/2-n/p$, the estimates on the line
\eqref{eq:lower} take the form
\begin{equation}\label{eq:ratio}
 \|e_\lambda\|_p\lesssim_\e
 \lambda^{(n-1)/2-n/p+\e}\|e_\lambda\|_2^{1-\beta}
 \big(\lambda^{-(n-2)/4}\|e_\lambda\|_{\KN{\lambda}}\big)^\beta.
\end{equation}
The growth exponent is $\tfrac{n-1}2-\tfrac np+(\tfrac14-\eta)\beta$.
It is least at $\beta(p)$ for $\eta<1/4$ and at $1-2/p$ for $\eta>1/4$.
At $\eta=1/4$ all pairs agree. Both ranges occur when $n\ge3$,
so no two distinct estimates on the segment are uniformly comparable.

For $n=2$ we have $\eta\le1/4$, so $(\sigma(p),\beta(p))$ is the
unique jointly sharp pair for every $2\le p\le\infty$.

\subsection{Comparison with microlocal Kakeya--Nikodym estimates}\label{sec:mkn}
Blair--Sogge \cite{BS2015micro,BS2017MKN} introduced a microlocal
version of the KN norm. For $n\ge3$ we follow Gao--Wu--Xi~\cite{GWX}.
Locally a geodesic is determined by its intersection $(y',0)$ with
a fixed transversal and its direction $\omega$ there. For dyadic $s$
and $\theta,v\in s\mathbb Z^{n-1}$, let $\mathcal Q_{\theta,v}^{\lambda,s}$
be a microlocal cutoff to $|\xi|_g\sim\lambda$ and
$|y'-v|+|\omega'-\theta|\lesssim s$. We set
\[
 \|f\|_{\mathrm{MKN}(\lambda)}
 =\sup_{\lambda^{-1/2+\e_0}\le s\le1}\ \sup_{\theta,v}
 s^{-(n-1)/2}\|\mathcal Q_{\theta,v}^{\lambda,s}f\|_2 .
\]
A finite partition of unity is understood. The cutoffs are isotropic,
with the same scale $s$ in position and direction.

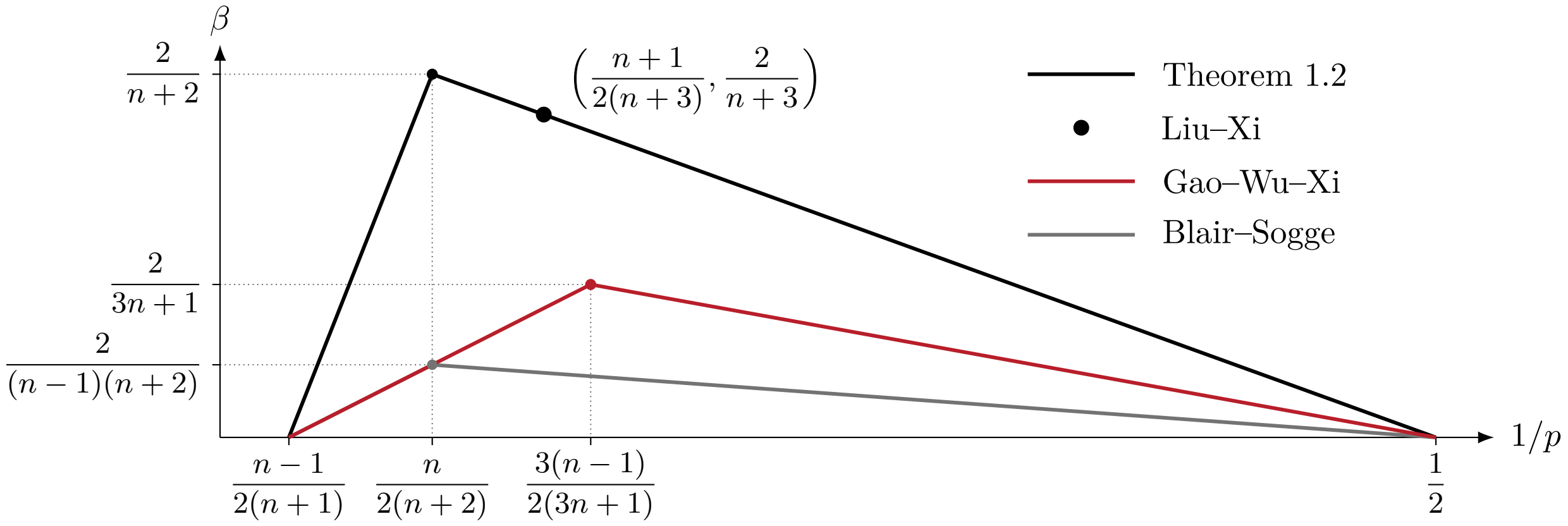
\begin{figure}[!t]
\centering
\begin{tikzpicture}[>=Latex,font=\small,line join=round]
\definecolor{mknred}{RGB}{184,30,42}
\coordinate (O) at (-.72,0);
\coordinate (C) at (0,0);
\coordinate (L) at (12,0);
\coordinate (N) at (1.5,3.8);
\coordinate (P) at ({8/3},{3.8*8/9});
\coordinate (B) at (1.5,{3.8/5});
\coordinate (M) at ({60/19},1.6);
\tikzset{guide/.style={black!55,line width=.38pt,densely dotted},
         bs/.style={black!55,line width=1.1pt},
         kn/.style={black,line width=1.1pt},
         mkn/.style={mknred,line width=1.1pt},
         xtick/.style={font=\footnotesize,anchor=base,yshift=-14pt,inner sep=0pt},
         ytick/.style={font=\footnotesize,anchor=base east,inner sep=0pt,
                       xshift=-2.5pt,yshift=-2.25pt}}
\draw[guide] (O |- N)--(N)--(N |- O)
             (O |- M)--(M)--(M |- O)
             (O |- B)--(B);
\draw[->] (O)--(12.61,0) node[right=1pt] {$1/p$};
\draw[->] (O)--(-.72,4.11) node[above=2.4pt,inner sep=0pt] {$\beta$};
\draw (C)--++(0,-2.3pt) node[xtick] {$\dfrac{n-1}{2(n+1)}$};
\draw (N |- O)--++(0,-2.3pt) node[xtick] {$\dfrac{n}{2(n+2)}$};
\draw (M |- O)--++(0,-2.3pt) node[xtick] {$\dfrac{3(n-1)}{2(3n+1)}$};
\draw (L)--++(0,-2.3pt) node[xtick] {$\dfrac{1}{2}$};
\draw (O |- N)--++(-2.3pt,0) node[ytick] {$\dfrac{2}{n+2}$};
\draw (O |- M)--++(-2.3pt,0) node[ytick] {$\dfrac{2}{3n+1}$};
\draw (O |- B)--++(-2.3pt,0) node[ytick] {$\dfrac{2}{(n-1)(n+2)}$};
\draw[kn] (C)--(N)--(L);
\draw[bs] (C)--(B)--(L);
\draw[mkn] (C)--(M)--(L);
\fill (N) circle (1.65pt);
\fill (P) circle (2.35pt);
\node[anchor=west,font=\footnotesize,inner sep=0pt,xshift=7pt,yshift=10pt]
 at (P) {$\Bigl(\dfrac{n+1}{2(n+3)},\dfrac{2}{n+3}\Bigr)$};
\fill[mknred] (M) circle (1.65pt);
\fill[black!55] (B) circle (1.55pt);
\begin{scope}[shift={(7.73,3.8)}]
\draw[kn] (0,0)--(1.12,0) node[right=4pt] {Theorem~\ref{th:powers}};
\fill (.56,-.56) circle (2.35pt);
\node[right=4pt] at (1.12,-.56) {Liu--Xi};
\draw[mkn] (0,-1.12)--(1.12,-1.12) node[right=4pt,black] {Gao--Wu--Xi};
\draw[bs] (0,-1.68)--(1.12,-1.68) node[right=4pt,black] {Blair--Sogge};
\end{scope}
\end{tikzpicture}
\caption{Powers at $\alpha=\sigma(p)$ for $n\ge3$.}
\label{fig:exponents}
\end{figure}

For $\e_0=\e_0(\e)>0$ sufficiently small, the spectral projector
estimate of Gao--Wu--Xi~\cite{GWX} gives
\[
 \|e_\lambda\|_p\lesssim_\e
 \lambda^{\sigma(p)+\e}\|e_\lambda\|_2^{1-\gamma(p)}
 \big(\lambda^{-(n-1)/4}\|e_\lambda\|_{\mathrm{MKN}(\lambda)}\big)^{\gamma(p)},
 \quad p_{\mathrm{MKN}}=\frac{2(3n+1)}{3(n-1)}\le p\le p_c .
\]
For spectral projectors they proved that $p_{\mathrm{MKN}}$ is the
sharp lower endpoint with the powers $(\sigma(p),\gamma(p))$.
Interpolation with $L^2$ gives $(\sigma(p),1/2-1/p)$ for
$2\le p\le p_{\mathrm{MKN}}$ (see the red curve in
Figure~\ref{fig:exponents}, drawn for $n=6$).
Since $\|e_\lambda\|_{\mathrm{MKN}(\lambda)}\lesssim_{\e_0}
\|e_\lambda\|_{\KN{\lambda}}$, the same powers hold in \eqref{eq:family}.
At $p=p_{\mathrm{KN}}$ this gives $\beta=\tfrac{2}{(n-1)(n+2)}$,
compared with $\tfrac{2}{n+2}$ in \eqref{eq:main}.

On manifolds of constant sectional curvature, Gao--Wu--Xi~\cite{GWX}
also obtained estimates for an anisotropic microlocal norm, allowing
different scales in the transverse directions. Determining all jointly
sharp pairs for eigenfunctions with either microlocal norm requires
further estimates and examples. We do not pursue this question here.

\subsection{Improved \texorpdfstring{$L^p$}{Lp} bounds for Hecke--Maass forms}
As in Hou~\cite{Hou3}, let
\[
 M=\Gamma\backslash\mathbb H^3,\qquad
 \mathbb H^3=\mathrm{SL}(2,\mathbb C)/\mathrm{SU}(2),
\]
where $\Gamma$ is a torsion-free cocompact arithmetic congruence
lattice arising from a quaternion division algebra over a number
field with one complex place. A Hecke--Maass form $\psi_\lambda$
on $M$ satisfies $-\Delta_g\psi_\lambda=\lambda^2\psi_\lambda$
and is an eigenfunction of all unramified Hecke operators.

By arithmetic amplification, Hou obtained the tube estimate
\begin{equation}\label{eq:hou}
 \sup_T\|\psi_\lambda\|_{L^2(T)}
 \lesssim_\e \lambda^{-1/20+\e}\|\psi_\lambda\|_2 .
\end{equation}
Thus $\|\psi_\lambda\|_{\KN{\lambda}}\lesssim_\e
\lambda^{9/20+\e}\|\psi_\lambda\|_2$ by \eqref{eq:KN}.
Theorem~\ref{th:main} with $n=3$ now gives the following.

\begin{corollary}\label{cor:maass}
Let $\psi_\lambda$ be as above. For every $\e>0$ we have
\[
 \|\psi_\lambda\|_{10/3}\lesssim_\e
 \lambda^{9/50+\e}\|\psi_\lambda\|_2 .
\]
\end{corollary}

At $p=10/3$, this lowers the exponent obtained by
Gao--Wu--Xi~\cite{GWX} and Liu--Xi~\cite{LX} from $19/100+\e$ to $9/50+\e$. Interpolation with
$L^2$ and \eqref{eq:sogge} at $p_c=4$ improves the bounds of
Liu--Xi for $3<p<4$.

\subsection{Tube averages and the Mizohata--Takeuchi problem}\label{sec:mt-intro}
Raising \eqref{eq:main} to the power $p_{\mathrm{KN}}=2+4/n$ gives
a weighted $L^2$ bound with $w=|e_\lambda|^{4/n}$.
On surfaces Gao--Miao--Xi \cite{GMX}
observed that the logarithmic $L^4$ estimate of Blair--Sogge implies
\[
 \|e_\lambda\|_4^4\lesssim_\e\lambda^\e\|e_\lambda\|_2^2
       \sup_{\gamma\in\Pi}\int_\gamma |e_\lambda|^2\,ds .
\]

Line integrals of the coefficients arise in the study of
Schr\"odinger equations \cite{Mizohata,Takeuchi}. Barcel\'o--Ruiz--Vega
\cite{BRV} linked such integrals to Fourier restriction via the Helmholtz equation.
Let $Ef=\widehat{f\,d\sigma}$ for surface
measure on a compact patch of a smooth strictly convex hypersurface
in $\R^n$ with nonvanishing Gaussian curvature. The local Mizohata--Takeuchi
conjecture asserted that for $R\ge1$ and $w\ge0$ supported in the cube
$B_R$ of side $R$ centered at the origin,
\[
 \int_{B_R}|Ef|^2 w\lesssim_\e R^\e\|f\|_{L^2(d\sigma)}^2
                  \sup_{\ell}\int_\ell w\,ds ,
\]
where $\ell$ ranges over lines. Cairo \cite{Cairo} showed that
the best constant in place of $C_\e R^\e$ grows at least like
$\log R$, which is consistent with the conjectured bound.
Cairo--Zhang \cite{CZ} obtained a power lower bound for some $C^k$
hypersurfaces of finite regularity. For the smooth hypersurfaces
above, including the sphere and paraboloid,
Cairo--Fenves--Kova\v c--Oliveira--Zakharov--Zhang \cite{CFKOZZ}
proved a lower bound $R^c$ for some $c>0$, disproving the conjecture.

Carbery--Iliopoulou--Wang \cite{CIW} proved a weighted estimate
with $L^{(n+1)/2}$ norms over tubes of length $R$ and radius
$\sqrt R$ in place of line integrals.
Taking $R=\lambda$ and dilating by $\lambda^{-1}$ gives the tube
dimensions in \eqref{eq:KN}. For $n\ge3$ Liu--Xi \cite{LX} proved
the corresponding estimate for approximate spectral projectors on $M$.
In particular, for $w\ge0$ and $r=(n+1)/2$ they obtained
\begin{equation}\label{eq:mt-intro}
 \int_M |e_\lambda|^2 w\,dV_g
 \lesssim_\e\lambda^\e\|e_\lambda\|_2^2
 \sup_T\left(\lambda^{(n-1)/2}\int_T w^r\,dV_g\right)^{1/r}.
\end{equation}
With $w=|e_\lambda|^{p-2}$ the left side is $\|e_\lambda\|_p^p$,
and $w^r=|e_\lambda|^2$ when $(p-2)r=2$. This gives the point
$p_0=2+4/(n+1)$ in Figure~\ref{fig:exponents}. Interpolating with
$L^2$ and \eqref{eq:sogge} at $p_c$, Liu--Xi obtained the KN power
$1-2/p$ for $2\le p\le p_0$ and $\tfrac{n-1}2\gamma(p)$ for
$p_0\le p\le p_c$. Theorem~\ref{th:powers} extends the first range
to $p_{\mathrm{KN}}$ and raises the power from $\tfrac{n-1}2\gamma(p)$
to $(n-1)\gamma(p)$ for $p_{\mathrm{KN}}\le p<p_c$.

For $w=|e_\lambda|^{4/n}$ we have $w^{n/2}=|e_\lambda|^2$, so
Theorem~\ref{th:main} gives \eqref{eq:mt-intro} with $r=n/2$.
A zonal harmonic shows that this is sharp (Section~\ref{sec:sharp}).

\subsection*{Idea of the proof of Theorem~\ref{th:main}}
Let $n\ge3$, $\rho=\sqrt\lambda$ and $q=p_{\mathrm{KN}}/2=1+2/n$.
The oscillatory integral representation of eigenfunctions, a Whitney
decomposition as in Blair--Sogge~\cite{BS2017MKN} and parabolic
rescaling reduce the proof to a bilinear estimate. For
$\dist(\supp f_1,\supp f_2)\ge\delta_0>0$ we show that
\[
 \|\mathcal H_1^\lambda f_1\,\mathcal H_2^\lambda f_2\|_{L^q(X)}^q
 \lesssim_{\e,\delta_0}\rho^\e
 \Big(\sum_{B\subset X}m_B(f_1)m_B(f_2)\Big)^{2/n}
 (\|f_1\|_2\|f_2\|_2)^{1-2/n}.
\]
The operators $\mathcal H_i^\lambda$ have a common phase $\phi^\lambda$
modeled on $x\cdot\xi+t\psi(\xi)$ with $\psi_{\xi\xi}$ definite.
Here $X$ is a finite union of $\rho$-cubes from a product grid in a
time interval of length $O(\rho^2)$. For a cube $B$ of side $R$ centered
at $z_B=(x_B,t_B)$ and $N_0$ large, put
\[
 m_B(f)=\int_{\R^{n-1}}|\widehat{f_{z_B}}(y)|^2
 (1+|y|^2/R^2)^{-N_0}\,dy,\qquad
 f_{z_B}(\xi)=e^{i\phi^\lambda(z_B,\xi)}f(\xi).
\]

For the paraboloid, two transverse tubes of width $\rho$ meet in
only $O_{\delta_0}(1)$ cubes $B$. Summing over wave packets gives
\[
 \sum_{B\subset X}m_B(f_1)m_B(f_2)
 \lesssim_{\delta_0}\|f_1\|_2^2\|f_2\|_2^2,
\]
so we recover Tao's local endpoint bilinear restriction
estimate~\cite{Tao2003}. For eigenfunctions we retain the overlap
sum. After undoing the rescaling we integrate one local mass along
the rays of the other and apply the KN bound.

We argue by induction on scales, first for constant coefficients.
To pass from $\rho$ to $\rho'=\rho^2$, take $\lambda=(\rho')^2$
and let $B$ and $Q$ have sides $\rho'$ and $\rho$, respectively.
Since $B$ has time length $\rho^2$, the induction hypothesis bounds
the $q$-th power of the bilinear $L^q(B)$ norm for data $g_{i,B}$
localized to $B$ by a multiple of
\[
 \Big(\sum_Q m_Q(g_{1,B})m_Q(g_{2,B})\Big)^{2/n}
 \big(\|g_{1,B}\|_2\|g_{2,B}\|_2\big)^{1-2/n},
\]
where the sum is over $Q$ meeting $B$.
A packet of width $\rho'$ can cross $\sim\rho'$ cubes $B$, so the
trivial estimate for $\sum_B\|g_{i,B}\|_2^2$ loses a factor $\rho'$.
If either input is spread out, transversality gives a compensating
gain in the sum over $Q$. When both inputs concentrate in tubes,
this gain may disappear, but the concentration itself gives a
better bound for $\sum_B\|g_{i,B}\|_2^2$.

To see which tubes matter, fix a wave packet of the second input
at scale $\rho$ in $B$ and a $1/\rho$-cap $\theta$ of the first.
All packets from $\theta$ meeting the fixed packet start within
$O(\rho)$ of a common line in the plane $t=t_B$. By transversality
each meets the fixed packet in only $O(1)$ cubes $Q$.

We therefore decompose the data on this plane according to their
mass in such tubes (cf.~\cite{Diag}). For the piece $f_{i,\theta}$ of
$f_i$ in a $1/\rho$-cap $\theta$, write
$h_{i,\theta}=\F^{-1}(e^{it_B\psi}f_{i,\theta})$. Then
$m_B(f_{i,\theta})$ is the weighted $L^2$ mass of $h_{i,\theta}$
near $x_B$. We take dyadic multiples $\nu_i$ of $\nu_0=\rho^{-(n-2)}$
in decreasing order. At level $\nu_i>\nu_0$ we select
a tube $T$ of radius $\rho$ if its unassigned part $Y(T)$ in
$|x-x_B|\lesssim\rho'$ satisfies
\[
 \int_{Y(T)}|h_{i,\theta}|^2\ge\nu_i m_B(f_{i,\theta}).
\]
We remove the shading $Y(T)$ and repeat until no such tube remains.
At the end of level $2\nu_i$ the mass left in any tube is at most
$2\nu_i m_B(f_{i,\theta})$. Thus $\nu_i$ measures the mass of one
shading relative to $m_B(f_{i,\theta})$. At $\nu_0$ we take the remainder.

Fix $(\nu_1,\nu_2)$. Projecting the selected pieces back to their
caps and summing in $\theta$ gives $g_{i,B}$. For each fixed packet
of the second input the tube bound gives a gain of $\nu_1$.
Reversing the roles gives $\nu_2$. Hence
\[
 \sum_Q m_Q(g_{1,B})m_Q(g_{2,B})
 \lesssim \min\{\nu_1,\nu_2\}\,m_B(f_1)m_B(f_2).
\]
The lower bound on the mass of a shading controls the number of
selected tubes. After rescaling each cap we use Plancherel along
the tube axis and Kim's weighted $L^2$ estimate~\cite{Kim} to
decouple in the $n-2$ transverse directions. This gives
\[
 \sum_B\|g_{i,B}\|_2^2
 \lesssim_\e(\rho')^\e\nu_i^{-2/(n-2)}\|f_i\|_2^2 .
\]
At the lowest level the trivial bound suffices since $\nu_0^{-2/(n-2)}=\rho'$.

After H\"older in $B$, each $L^2$ estimate contributes $\nu_i^{-1/n}$, and
\[
 \min\{\nu_1,\nu_2\}^{2/n}(\nu_1\nu_2)^{-1/n}\le1 .
\]
The $O((\log\rho')^2)$ pairs of levels cost at most $(\rho')^\e$.
For variable coefficients we freeze the phase on each $B$ and
use the original phase to sum over $B$.

\begin{samepage}
\small
\medskip\noindent\textbf{Acknowledgments.}
This work is supported by the National Key R\&D Program of China under
Grant No.~2024YFA1015400. The author is supported by the NNSF under Grant
Nos.~12301121, 12371095 and 12426204, and by the Science and Technology
Program of the Beijing Municipal Education Commission under Grant
No.~KM202410028022.\par

\smallskip\noindent\textbf{AI usage.}
My original plan was to derive Theorem~\ref{th:main} from a refinement
of Tao's bilinear restriction estimate~\cite{Tao2003}. GPT~6.2 helped me explore this approach.
GPT~6.3 suggested a key idea for the proof and helped me revise
the manuscript.\par
\end{samepage}

\medskip\noindent\textbf{Conventions and notation.}
Write $d=n-1$ and $a_+=\max\{a,0\}$. We use the
unitary Fourier transform. Gradients are column vectors, and
$\phi_{x\xi}=\partial_\xi\phi_x=(\partial_{x_i}\partial_{\xi_j}\phi)_{i,j}$.
We write $A\sim B$ if $A\lesssim B$ and $B\lesssim A$.
Implicit constants may depend on $(M,g)$ and the exponents.

\section{Bilinear reduction}\label{sec:local}
We use the standard oscillatory integral representation of eigenfunctions
and a Whitney decomposition to reduce Theorem~\ref{th:main} to
the bilinear estimate in Proposition~\ref{prop:bil}.
Let $n\ge3$, $q=p_{\mathrm{KN}}/2=1+2/n$ and $\|e_\lambda\|_2=1$. Set
\[
 \mu=\sup_T\int_T|e_\lambda|^2\,dV_g,\qquad
 \|e_\lambda\|_{\KN{\lambda}}^2=\lambda^{d/2}\mu .
\]
By \eqref{eq:average}, $\lambda^{-d/2}\lesssim\mu\le1$. In view of
\eqref{eq:sogge} it suffices to prove, for $\lambda$ large,
\begin{equation}\label{eq:goal}
 \|e_\lambda\|_{L^{2q}(M)}^{2q}
 \lesssim_\e\lambda^\e(\lambda^{d/2}\mu)^{2/n}.
\end{equation}

By elliptic regularity~\cite{Zw} and a partition of unity near $S^*M$,
we need only estimate $\chi_\lambda e_\lambda$ modulo
$O(\lambda^{-\infty})$ in $C^\infty$. Here $\chi_\lambda$ has symbol
$\chi(y,\eta/\lambda)$ with $\chi$ smooth and supported near a unit covector.
Choose Fermi coordinates $y=(v,s)$ with $g=ds^2+g_s$ and this covector
equal to $ds$ at the origin. At the simple positive normal root we
factor the principal symbol as in~\cite{KTZ}. Successive symbolic
division gives, microlocally to all orders, an elliptic left factor
and a first-order evolution operator in $s$.

Let $\Omega_0$ be a small cube about the origin containing $\supp_y\chi$,
with $2\Omega_0$ in the chart. Take a small fixed interval $I_0$ containing
the $s$-projection of $2\Omega_0$ in its interior and write
\[
 z=(x,t)=\lambda(v,s),\qquad \Omega=\lambda\Omega_0,\qquad I=\lambda I_0 .
\]
Applying $\chi_\lambda$ to the short-time parametrix~\cite{BS2017MKN}
changes only the amplitude by stationary phase. Thus
\begin{equation}\label{eq:representation}
 (\chi_\lambda e_\lambda)(z/\lambda)
 =\lambda^{d/2}\mathcal H^\lambda f(z)+O(\lambda^{-\infty}),
 \qquad z\in\Omega,\quad \|f\|_2\lesssim1 .
\end{equation}
In the notation of Gao--Wu--Xi \cite{GWX},
\[
 \mathcal H^\lambda f(z)=(2\pi)^{-d/2}
       \int e^{i\phi^\lambda(z,\xi)}a^\lambda(z,\xi)f(\xi)\,d\xi,
 \qquad z=(x,t)\in\R^d\times I ,
\]
where $\phi^\lambda(z,\xi)=\lambda\phi(z/\lambda,\xi)$ and
$a^\lambda(z,\xi)=a(z/\lambda,\xi)$. In \eqref{eq:representation},
$a$ is uniformly smooth, $\supp a(\cdot,\xi)\subset\Omega_0$,
and the phase solves
\[
 \phi_s=(1-|\phi_v|_{g_s}^2)^{1/2},\qquad \phi(v,0,\xi)=v\cdot\xi .
\]
Here $f$ is the semiclassical Fourier transform of the localized data
for this branch on $s=0$. The initial cutoff is supported near $\xi=0$
and equals one near the traces of the rays through $\supp\chi$.
We bound $\|f\|_2$ in the proof of Lemma~\ref{lem:ray}.

For the bilinear estimate take $|I|\lesssim\lambda$ and $f\in L^2$
supported in a fixed frequency ball. On a slightly larger ball we
allow measurable amplitudes with $|\partial_\xi^\alpha a|\le C_\alpha$
and assume that the real phase satisfies
\begin{equation}\label{eq:phase}
 \phi_s=\psi(v,s,\phi_v),\qquad
 \|\phi_{v\xi}-I_d\|\le1/4,\qquad
 \psi_{\zeta\zeta}\ge cI_d\ \text{or}\ \psi_{\zeta\zeta}\le-cI_d .
\end{equation}
Here $v\in\R^d$ and $s$ lies in a fixed neighborhood of $I/\lambda$.
We assume $|\phi_v|<r$ and impose the Hessian bound for $|\zeta|<2r$.
We fix $c,r>0$ and all $C^j$ bounds on $\phi-v\cdot\xi$ and $\psi$.

For \eqref{eq:representation} we extend $g_s$ smoothly in $v$,
close to the Euclidean metric and equal to it off a fixed ball.
For small $|s|$, $r$ and $|\xi|$, \eqref{eq:phase} follows from
$\phi_{v\xi}=I_d+O(|s|)$ and strict concavity of the positive root.

\begin{samepage}
Fix an integer $N_0>10(d+1)$ and put
$w_R(u)=\br{u/R}^{-2N_0}$, where $\br u=(1+|u|^2)^{1/2}$, $u\in\R^d$.
Write $B_R$ for a cube of side $R$ and $T_R$ for a tube of transverse
scale $R$. In $cB_R$ we dilate about the center and in $cT_R$ only
in the transverse directions. In the coordinates $z=\lambda(v,s)$
the tubes defining $\mu$ have transverse scale $\lambda^{1/2}$.
For $z=(x,t)$ and $B=B_{\lambda^{1/2}}$ centered at $z_B$, set
\begin{equation}\label{eq:profile}
 f_z(\xi)=e^{i\phi^\lambda(z,\xi)}f(\xi),\qquad
 m_z(f)=\|\widehat{f_z}\|_{L^2(w_{\lambda^{1/2}})}^2,\qquad m_B(f)=m_{z_B}(f).
\end{equation}
\end{samepage}
The Fourier transform is in $\xi$. For $\phi^\lambda=x\cdot\xi+t\psi(\xi)$
we have $\widehat{f_z}(u)=\F^{-1}(e^{it\psi}f)(x-u)$. Thus $m_z(f)$
measures the $L^2$ mass near $x$ at time $t$, as in Tao's definition of
local energy~\cite{Tao2020}. For any phase it is independent of $a$.

By the uncertainty principle,
\begin{equation}\label{eq:slice}
 m_z(f)\sim m_{z'}(f)\quad\text{if }|z-z'|\lesssim \lambda^{1/2} .
\end{equation}
If $f_\theta$ is supported in a $\lambda^{-1/2}$-cap $\theta$ and $\xi_\theta\in\theta$,
then
\begin{equation}\label{eq:pack}
 m_z(f_\theta)\sim m_{z'}(f_\theta)\quad\text{if}\quad
 |\phi_\xi^\lambda(z,\xi_\theta)-\phi_\xi^\lambda(z',\xi_\theta)|\lesssim \lambda^{1/2} .
\end{equation}
Indeed, by Plancherel and duality,
\begin{equation}\label{eq:sob}
 m_z(f)\sim\sup_g|\langle f_z,g\rangle|^2,\qquad
 g\in\mathcal S(\R^d),\quad
 \sum_{|\alpha|\le N_0}\|(\lambda^{-1/2}\partial_\xi)^\alpha g\|_2^2\le1 .
\end{equation}
The sum is comparable to $\|\widehat g\|_{L^2(w_{\lambda^{1/2}}^{-1})}^2$.
By the product rule, $m_z(bf)\lesssim m_z(f)$ whenever
$|\partial_\xi^\alpha b|\lesssim_\alpha\lambda^{|\alpha|/2}$ for
$|\alpha|\le N_0$. The same argument works with any width $R$
in place of $\lambda^{1/2}$.
For \eqref{eq:slice} we take
$b=e^{\pm i(\phi^\lambda(z,\cdot)-\phi^\lambda(z',\cdot))}$.
For \eqref{eq:pack} we use the same multipliers cut off to $2\theta$.
On $2\theta$ the $\xi$-gradient of the phase difference is $O(\lambda^{1/2})$
by Taylor's formula, since the second and higher derivatives are $O(\lambda)$.

For a frequency cube $\tau$ of side at least $\lambda^{-1/2}$, write
$f_\tau=\chi_\tau f$, where $\supp\chi_\tau\subset\tfrac54\tau$ and
$|\partial^\alpha\chi_\tau|\lesssim_\alpha \lambda^{|\alpha|/2}$.
If the cubes $2\tau$ have bounded overlap and $\supp g_\tau\subset\tau$, then
\begin{equation}\label{eq:caps}
 \sum_\tau m_z(f_\tau)\lesssim m_z(f),\qquad
 m_z\Big(\sum_\tau g_\tau\Big)\lesssim\sum_\tau m_z(g_\tau).
\end{equation}
Both estimates follow by duality from the product rule and bounded
overlap in \eqref{eq:sob}. For the second we use auxiliary cutoffs
equal to one on $\tau$ and supported in $2\tau$.

Finally, at each fixed $t$ we have
\begin{align}
 \|\mathcal H^\lambda f(\cdot,t)\|_2&\lesssim\|f\|_2, \label{eq:slice-upper}\\
 \int_{\R^d}m_z(f)\,dx&\lesssim \lambda^{d/2}\|f\|_2^2 . \label{eq:mass-slice}
\end{align}
For \eqref{eq:slice-upper} we insert a fixed cutoff in $\xi$.
By \eqref{eq:phase} and integration by parts in $\xi$, the $TT^*$
kernel is $O_N(\br{x-x'}^{-N})$. For \eqref{eq:mass-slice} apply
\eqref{eq:slice-upper} with $a=1$ to $e^{-iu\cdot\xi}f$
and use $\int w_{\lambda^{1/2}}(u)\,du\sim \lambda^{d/2}$.

The following bilinear estimate will be proved in Section~\ref{sec:pair}.
\begin{proposition}\label{prop:bil}
Let $\mathcal H_1^\lambda$ and $\mathcal H_2^\lambda$ have a common phase
satisfying \eqref{eq:phase} and possibly different amplitudes as above.
Suppose $\dist(\supp f_1,\supp f_2)\ge\delta_0>0$.
Let $X\subset\R^d\times I$ be a finite union of $\lambda^{1/2}$-cubes $B$
from a fixed product grid. Then for every $\e>0$,
\begin{equation}\label{eq:bil}
 \|\mathcal H_1^\lambda f_1\,\mathcal H_2^\lambda f_2\|_{L^q(X)}^q
 \lesssim_{\e,\delta_0} \lambda^\e
       (\|f_1\|_2\|f_2\|_2)^{1-2/n}
       \Big(\sum_{B\subset X} m_B(f_1)m_B(f_2)\Big)^{2/n}.
\end{equation}
For $\lambda$ in a fixed bounded range the estimate holds without the
separation hypothesis, with a constant depending on that range.
\end{proposition}

\subsection{Local mass and geodesic tubes}\label{sub:phase}
To estimate the sum in \eqref{eq:bil} for a Whitney pair we shall
integrate one local mass along the rays of the other. We work on
$2\Omega$ to allow for cubes that meet the boundary after rescaling.

\begin{lemma}\label{lem:ray}
One can choose $f$ in \eqref{eq:representation} so that for every cube
$\tau$ of side at least $\lambda^{-1/2}$,
\begin{equation}\label{eq:mass-ray}
 \int_{2\Omega}m_z(f_\tau)m_z(f)\,dz
       \lesssim \lambda^{(n+1)/2}\mu\,\|f_\tau\|_2^2 .
\end{equation}
\end{lemma}

\begin{proof}
We first reduce \eqref{eq:mass-ray} to an estimate on a single ray.
For $x_0\in\R^d$ and $\xi$ in the patch let
\begin{equation}\label{eq:curv}
 \gamma_{x_0,\xi}=\{z=(x,t)\in\R^d\times I:
                          \phi^\lambda_\xi(z,\xi)=x_0\}.
\end{equation}
By \eqref{eq:phase}, $x\mapsto\phi^\lambda_\xi(x,t,\xi)$ is
bi-Lipschitz onto $\R^d$ at each $t$. Thus $\gamma_{x_0,\xi}$ is
a graph $z(t)=(x(t),t)$, with $x(0)=x_0$ since
$\phi(v,0,\xi)=v\cdot\xi$.

Write $f_\tau=\sum_\theta f_\theta$, where $f_\theta=\chi_\theta f_\tau$
and the $\chi_\theta$ form a smooth partition of unity on
$\lambda^{-1/2}$-caps $\theta$ whose doubles have bounded overlap.
By \eqref{eq:pack}, $m_{z(t)}(f_\theta)\sim m_{z(0)}(f_\theta)$ along
$\gamma_{x_0,\xi_\theta}$.
Applying \eqref{eq:caps} and changing variables from $x$ to $x_0$ at
each $t$, we obtain
\[
 \begin{aligned}
 \int_{2\Omega}m_z(f_\tau)m_z(f)\,dz
 &\lesssim\sum_\theta\int_{\R^d}m_{z(0)}(f_\theta)
     \left(\int_{\gamma_{x_0,\xi_\theta}\cap2\Omega}m_z(f)\,dt\right)dx_0\\
 &\lesssim \lambda^{d/2}\|f_\tau\|_2^2
        \sup_\gamma\int_{\gamma\cap2\Omega}m_z(f)\,dt .
 \end{aligned}
\]
Here we used \eqref{eq:mass-slice} at $t=0$ and
$\sum_\theta\|f_\theta\|_2^2\lesssim\|f_\tau\|_2^2$.
It remains to prove, for the rays in \eqref{eq:curv},
\begin{equation}\label{eq:ray-kn}
 \sup_\gamma\int_{\gamma\cap2\Omega}m_z(f)\,dt\lesssim \lambda\mu .
\end{equation}

Differentiating $\phi_\xi^\lambda(z(t),\xi)=x_0$ and using \eqref{eq:phase},
we obtain
\begin{equation}\label{eq:velocity}
 \dot x(t)=-\psi_\zeta(z(t)/\lambda,\phi^\lambda_x(z(t),\xi)).
\end{equation}
In the original coordinates a ray $\gamma$ meeting $2\Omega$ is given by
$y(s)=\lambda^{-1}z(\lambda s)=(v_\gamma(s),s)$.
Since $\dot y=\nabla_g\phi/\phi_s$ and $|\nabla_g\phi|_g=1$,
$y(s)$ parametrizes a geodesic. Taking $\Omega_0$ and $I_0$
sufficiently small, we may assume that it stays in the chart and
has length at most one.

We recover the same $f$ from each section $s=\mathrm{const}$.
To separate the two signs of the normal frequency before restriction,
put $\widetilde e_\lambda=\widetilde\chi_\lambda e_\lambda$, where
$\widetilde\chi_\lambda$ is a fixed microlocal cutoff to the positive
branch. Its symbol is one near the rays issuing from the support of
the initial cutoff for all $s\in I_0$.

Let $P_s$ be the Poisson operator taking the initial Fourier data
before localization to the section at $s$ (cf.~\cite{NSZ}).
On these rays $P_s$ is
elliptic with phase $\phi(v,s,\xi)$. Since $\phi_{v\xi}$ is invertible,
$P_s^*P_s$ is an elliptic pseudodifferential operator there~\cite{Zw}. Applying
a parametrix for $P_s^*P_s$ to $P_s^*\widetilde e_\lambda(\cdot,s)$
and inserting the initial cutoff in Fourier coordinates, we obtain
\begin{equation}\label{eq:inverse}
 f=\widetilde P_s^*\big(\widetilde e_\lambda(\cdot,s)\big)
       +O_{L^2}(\lambda^{-\infty}),\qquad s\in I_0 ,
\end{equation}
where $\widetilde P_s$ has kernel
$(\lambda/2\pi)^{d/2}e^{i\lambda\phi(v,s,\xi)}b(v,s,\xi)$
with $b$ uniformly smooth and compactly supported in $(v,\xi)$.
By \eqref{eq:slice-upper} with $x=\lambda v$,
$\|\widetilde P_s\|_{2\to2}\lesssim1$. Squaring the $L^2$ bound
from \eqref{eq:inverse} and integrating in $s$ over $I_0$, we obtain
$\|f\|_2\lesssim\|\widetilde e_\lambda\|_2+O(\lambda^{-\infty})\lesssim1$.

We also have the same tube bound for $\widetilde e_\lambda$.
Indeed, the kernel of $\widetilde\chi_\lambda$ is
$O_N(\lambda^n\br{\lambda(y-y')}^{-N})$, so by Schur's test,
\begin{equation}\label{eq:mass-kn}
 \int_T|\widetilde e_\lambda|^2\,dV_g
 \lesssim\int_{2T}|e_\lambda|^2\,dV_g
            +O(\lambda^{-\infty})\lesssim\mu .
\end{equation}

We localize \eqref{eq:inverse} to a transverse ball of radius
$\lambda^{-1/2}$. For $z=\lambda(v_0,s)$ we have
\begin{equation}\label{eq:weighted-slice}
 m_z(f)
 \lesssim\int w_{\lambda^{-1/2}}(v-v_0)|\widetilde e_\lambda(v,s)|^2\,dv
              +O(\lambda^{-\infty}).
\end{equation}
To prove this, test $f_z$ against $g$ in \eqref{eq:sob}.
By \eqref{eq:inverse} this amounts, up to a negligible error, to
testing $\widetilde e_\lambda(\cdot,s)$ against
$\widetilde P_s(e^{-i\lambda\phi(v_0,s,\cdot)}g)$.
This test function has bounded $L^2_v$ norm even after multiplication
by $(\lambda^{1/2}(v-v_0))^\alpha$, $|\alpha|\le N_0$. In fact,
\[
 \phi_\xi(v,s,\xi)-\phi_\xi(v_0,s,\xi)=A(v-v_0),
\]
where $A$ is the average of $\partial_v\phi_\xi$ on the segment
from $v_0$ to $v$. By \eqref{eq:phase}, $\|A-I_d\|\le1/4$ and
$A^{-1}$ has uniformly bounded $\xi$-derivatives. Integrating by
parts in $\xi$, we can replace each factor $\lambda^{1/2}(v-v_0)$ by a scaled
derivative $\lambda^{-1/2}\partial_\xi$ on the amplitude or on $g$.
Now apply \eqref{eq:slice-upper} to
$(\lambda^{-1/2}\partial_\xi)^\beta g$, $|\beta|\le|\alpha|$,
with the resulting amplitudes. This proves \eqref{eq:weighted-slice}
by weighted Cauchy--Schwarz.

Take $v_0=v_\gamma(s)$ in \eqref{eq:weighted-slice} and integrate
with $dt=\lambda\,ds$. Let $T$ be the tube about a unit geodesic
segment containing $y(I_0)$. Covering $rT$ by $O(r^d)$ tubes of
radius $\lambda^{-1/2}$ and applying \eqref{eq:mass-kn}, we obtain
\[
 \int_{\gamma\cap2\Omega}m_z(f)\,dt
 \lesssim\lambda\sum_{r=1,2,4,\ldots}r^{-2N_0}
                 \int_{rT}|\widetilde e_\lambda|^2\,dV_g
           +O(\lambda^{-\infty})
 \lesssim\lambda\mu .
\]
Here $2N_0>d$ and $\mu\gtrsim\lambda^{-d/2}$.
\end{proof}

\subsection{Parabolic rescaling of a pair of caps}\label{sec:rescale}
We next rescale a pair of caps as in~\cite{GHI}. The preimage of
each cube in \eqref{eq:bil} is a tube on which both local masses
are essentially constant. This will allow us to apply Lemma~\ref{lem:ray}.

By taking the frequency patch in \eqref{eq:representation} small and
translating the grid, we may assume it lies inside a small dyadic
cube whose fixed dilate is contained in the enlarged patch.
Let $\tau_1,\tau_2$ be dyadic subcubes of side $1/K$ with
$\dist(\tau_1,\tau_2)\lesssim 1/K$ and $K\le\lambda^{1/2}/C$, where $C$
is a large constant depending on the phase and the chart.
Omitting zero terms, fix $\xi_0\in\supp f_{\tau_1}$ and set
\begin{equation}\label{eq:rho}
 y=K^{-1}\phi_\xi^\lambda(z,\xi_0),\qquad s=t/K^2,\qquad
 \eta=K(\xi-\xi_0),\qquad \lambda'=\lambda/K^2.
\end{equation}
In these coordinates the phase and the data are
\begin{equation}\label{eq:resphase}
 \begin{aligned}
 \widetilde\phi^{\lambda'}(y,s,\eta)
    &=\phi^\lambda(z,\xi_0+\eta/K)-\phi^\lambda(z,\xi_0),\\
 g_i(\eta)&=K^{-d/2}f_{\tau_i}(\xi_0+\eta/K),\qquad
 \|g_i\|_2=\|f_{\tau_i}\|_2 .
 \end{aligned}
\end{equation}
Write $K'=\sqrt{\lambda'}=\lambda^{1/2}/K$ for the new transverse scale.
Let $X$ be the union of the cubes $B_{K'}$ in a fixed product grid
that meet the image of $\Omega$ under \eqref{eq:rho}. We compute
$m_{B_{K'}}(g_i)$ with the rescaled phase and $w_{K'}$.

\begin{lemma}\label{lem:rescale}
For each pair $\tau_1,\tau_2$ as above and $i=1,2$,
\begin{equation}\label{eq:weighted-row}
 \sum_{B_{K'}\subset X} m_{B_{K'}}(g_1)m_{B_{K'}}(g_2)
 \lesssim \frac{1}{K\lambda^{n/2}}\int_{2\Omega}
              m_z(f_{\tau_i})m_z(f)\,dz .
\end{equation}
Let $\mathcal H^\lambda_j$, $j=1,2$, have phase $\phi^\lambda$ and
amplitudes satisfying $|(K^{-1}\partial_\xi)^\alpha a_j^\lambda|\lesssim_\alpha1$.
Denote by $\widetilde{\mathcal H}^{\lambda'}_j$ the operators with
phase $\widetilde\phi^{\lambda'}$ and amplitudes
$a_j^\lambda(z,\xi_0+\eta/K)$ in the coordinates \eqref{eq:rho}.
Then
\begin{equation}\label{eq:factor}
 \|\mathcal H^\lambda_1 f_{\tau_1}\,
   \mathcal H^\lambda_2 f_{\tau_2}\|_{L^q(\Omega)}^q
 \lesssim K^{2/n}
 \|\widetilde{\mathcal H}^{\lambda'}_1 g_1\,
   \widetilde{\mathcal H}^{\lambda'}_2 g_2\|_{L^q(X)}^q .
\end{equation}
The rescaled phase and amplitudes satisfy the bounds in
Proposition~\ref{prop:bil} uniformly in $K$.
\end{lemma}

\begin{proof}
Changing variables in the oscillatory integrals gives
\[
 \mathcal H^\lambda_j f_{\tau_j}(z)
 =K^{-d/2}e^{i\phi^\lambda(z,\xi_0)}
       (\widetilde{\mathcal H}^{\lambda'}_j g_j)(y,s).
\]
Since $dz\sim K^{d+2}\,dy\,ds$ by \eqref{eq:phase} and
$d+2-dq=2/n$, this proves \eqref{eq:factor}. The rescaled amplitudes
have uniformly bounded derivatives in $\eta$ since
$\partial_\eta=K^{-1}\partial_\xi$.

To check \eqref{eq:phase}, put $J=\partial_x\phi^\lambda_\xi(z,\xi_0)$ and
$\zeta_0=\phi^\lambda_x(z,\xi_0)$. Differentiating \eqref{eq:resphase}
and using \eqref{eq:rho}, we get
\[
 \partial_y\widetilde\phi^{\lambda'}_\eta
 =\partial_x\phi^\lambda_\xi(z,\xi_0+\eta/K)J^{-1}=I_d+O(K^{-1})
\]
for bounded $\eta$. The rescaled supports lie in a fixed ball
since $\dist(\tau_1,\tau_2)\lesssim 1/K$. By taking the original
patch small we may assume $K$ is large enough for \eqref{eq:phase}
on a slightly larger ball. Moreover,
$\phi^\lambda_x(z,\xi_0+\eta/K)-\zeta_0
=K^{-1}J^\top\widetilde\phi^{\lambda'}_y$.
For fixed $y$ we have $dx/dt=-\psi_\zeta(z/\lambda,\zeta_0)$
by \eqref{eq:curv} and \eqref{eq:velocity}. The chain rule now gives
$\partial_s\widetilde\phi^{\lambda'}=
\widetilde\psi(y/\lambda',s/\lambda',\widetilde\phi^{\lambda'}_y)$,
where, suppressing $z/\lambda$ in $\psi$,
\begin{equation}\label{eq:hamiltonian}
 \widetilde\psi(y/\lambda',s/\lambda',\zeta')
 =K^2\big[\psi(\zeta_0+w)-\psi(\zeta_0)
                    -\psi_\zeta(\zeta_0)\cdot w\big],
 \qquad w=K^{-1}J^\top\zeta'.
\end{equation}
In particular,
\[
 \widetilde\psi_{\zeta'\zeta'}=J\psi_{\zeta\zeta}(\zeta_0+w)J^\top,
 \qquad
 (\lambda')^{-1}\widetilde\phi^{\lambda'}_{\eta\eta}
     =\phi_{\xi\xi}(z/\lambda,\xi_0+\eta/K).
\]
Since $\widetilde\phi_y^{\lambda'}(y,s,0)=0$, the mixed Hessian
bound gives $|\widetilde\phi_y^{\lambda'}|\lesssim|\eta|$.
Choose a fixed $r'$ larger than this bound on the rescaled patch.
For $|\zeta'|<2r'$ we have $|w|\lesssim r'/K$, so
$|\zeta_0+w|<2r$ for large $K$. Thus $\widetilde\psi_{\zeta'\zeta'}$
is uniformly definite. The two Hessians have uniform $C^j$ bounds in the rescaled
variables $y/\lambda',s/\lambda'$ and frequency. Indeed,
$\phi_\xi(z/\lambda,\xi_0)=y/(K\lambda')$ and $t/\lambda=s/\lambda'$,
so the derivatives of $z/\lambda$ of positive order are bounded by
\eqref{eq:phase}. Both $\widetilde\psi$ and
$(\widetilde\phi^{\lambda'}-y\cdot\eta)/\lambda'$ vanish to second
order at zero frequency. Integrating the Hessians twice gives the
required bounds.

The coordinates \eqref{eq:rho} straighten the rays of frequency $\xi_0$.
By \eqref{eq:phase} each cube $B_{K'}\subset X$ pulls back to a curved
tube of transverse scale $\lambda^{1/2}$ and length $K\lambda^{1/2}$,
\[
 T=T_{\lambda^{1/2}}=\{z:(K^{-1}\phi^\lambda_\xi(z,\xi_0),t/K^2)\in B_{K'}\}.
\]
Since the central ray has bounded speed and $T$ meets $\Omega$,
the bound $K\lambda^{1/2}\le\lambda/C$ gives $T\subset2\Omega$ for large $C$.

For $z\in T$ let $z'=(y,s)\in B_{K'}$ be its image. Then
\begin{equation}\label{eq:compare}
 m_{B_{K'}}(g_i)\sim m_{z'}(g_i)=m_z(f_{\tau_i}),\qquad i=1,2 .
\end{equation}
The comparison is \eqref{eq:slice} at scale $K'$. For the equality,
\eqref{eq:resphase} gives
$|\widehat{(g_i)_{z'}}(u)|=K^{d/2}|\widehat{(f_{\tau_i})_z}(Ku)|$,
and $KK'=\lambda^{1/2}$.
Since $|T|\sim K\lambda^{n/2}$ and the tubes have disjoint interiors,
averaging \eqref{eq:compare} over each $T$ gives
\[
 \sum_{B_{K'}\subset X}m_{B_{K'}}(g_1)m_{B_{K'}}(g_2)
 \lesssim \frac1{K\lambda^{n/2}}\int_{2\Omega}
             m_z(f_{\tau_1})m_z(f_{\tau_2})\,dz .
\]
Applying \eqref{eq:caps} to either factor proves \eqref{eq:weighted-row}.
\end{proof}

\subsection{Whitney decomposition}\label{sec:return}
To deduce Theorem~\ref{th:main} from Proposition~\ref{prop:bil},
take $f$ in \eqref{eq:representation} as in Lemma~\ref{lem:ray}.
Let $K_0$ be the largest dyadic number with $K_0\le\lambda^{1/2}/C$.
Choose a smooth partition of unity $\{\chi_\vartheta\}$ subordinate
to the $\frac54$-dilates of the cubes of side $1/K_0$ on the patch.
For dyadic $K\le K_0$ and cubes $\tau$ of side $1/K$ in the
initial cube of Section~\ref{sec:rescale}, put
$\chi_\tau=\sum_{\vartheta\subseteq\tau}\chi_\vartheta$ and $f_\tau=\chi_\tau f$.
Write $\tau_1\sim\tau_2$ if the cubes have disjoint closures but
their parents touch. At $K=K_0$ we also allow
cubes that touch or coincide. Thus
\begin{equation}\label{eq:mode}
 (\mathcal H^\lambda f)^2
 =\sum_{1\le K\le K_0}\ \sum_{\tau_1\sim\tau_2}
   \mathcal H^\lambda f_{\tau_1}\,\mathcal H^\lambda f_{\tau_2}.
\end{equation}

Since $1\le q\le2$, the almost orthogonality argument of
Blair--Sogge \cite{BS2015high} gives, for each $K$,
\begin{equation}\label{eq:synthesis}
 \Big\|\sum_{\tau_1\sim\tau_2}
   \mathcal H^\lambda f_{\tau_1}\,\mathcal H^\lambda f_{\tau_2}\Big\|_q^q
 \lesssim \sum_{\tau_1\sim\tau_2}
 \|\mathcal H_1^\lambda f_{\tau_1}\,
   \mathcal H_2^\lambda f_{\tau_2}\|_{L^q(\Omega)}^q .
\end{equation}
Here the two amplitudes on the right may depend on the pair and
satisfy the bounds in Lemma~\ref{lem:rescale}. We recall why these
bounds are uniform. For fixed $t$ localize $x$ smoothly to cubes
$B_{\lambda/K}$ with centers $x_0$. On each cube the product phase
has spatial gradient in a ball of radius $O(1/K)$ about
$2\phi^\lambda_x(x_0,t,\xi_{\tau_1})$, where $\xi_{\tau_1}$ is the
center of $\tau_1$. These balls have bounded overlap by \eqref{eq:phase}
since each $\tau_1$ has $O(1)$ partners.

Following Blair--Sogge, we remove the central modulation and apply
$(1-K^2\Delta_x)^N$ to the localized product, with $N$ large.
The inverse multipliers have kernels with uniformly bounded $L^1$
norms. After translation to the frequency centers, the sum of the
squared moduli of their symbols is $O(1)$. Interpolation between
$L^1$ and $L^2$ gives \eqref{eq:synthesis}.
For $\xi\in 2\tau_j$ and $x\in 2B_{\lambda/K}$,
\[
 \phi_x^\lambda(x,t,\xi)-\phi_x^\lambda(x_0,t,\xi_{\tau_1})=O(K^{-1})
\]
also after applying powers of $K\partial_x$ and $K^{-1}\partial_\xi$,
since $K^2\le\lambda$. The original amplitude in \eqref{eq:representation} is smooth in
both variables. Thus by the product rule the new amplitudes, cut
off to $2\tau_j$, satisfy
$|(K^{-1}\partial_\xi)^\alpha a_j^\lambda|\lesssim_\alpha1$.
We keep the finer cutoff $\chi_{\tau_j}$ in $f_{\tau_j}$. Grouping
the spatial cubes into $O(1)$ families with disjoint doubles, we
absorb their cutoffs in the amplitudes and take the largest of the
finitely many norms for each pair.

For $\tau_1\sim\tau_2$ of side $1/K$, take $K'=\lambda^{1/2}/K$,
$g_1,g_2$ and $X$ as in Section~\ref{sec:rescale}.
Lemmas~\ref{lem:rescale} and~\ref{lem:ray} give, for $i=1,2$,
\begin{equation}\label{eq:squares}
 \begin{aligned}
 \sum_{B_{K'}\subset X} m_{B_{K'}}(g_1)m_{B_{K'}}(g_2)
 &\lesssim \frac{1}{K\lambda^{n/2}}\int_{2\Omega}m_z(f_{\tau_i})m_z(f)\,dz\\
 &\lesssim K'\mu\|f_{\tau_i}\|_2^2 .
 \end{aligned}
\end{equation}
Taking the geometric mean, we may replace $\|f_{\tau_i}\|_2^2$ by
$\|g_1\|_2\|g_2\|_2$. For $K<K_0$ the rescaled supports are separated
by a fixed distance, while for $K=K_0$ we have $C\le K'<2C$.
Hence we can apply Proposition~\ref{prop:bil} in \eqref{eq:factor}
at every scale. By \eqref{eq:squares} and $KK'=\lambda^{1/2}$,
\begin{equation}\label{eq:separated}
 \begin{aligned}
 \|\mathcal H^\lambda_1 f_{\tau_1}\,
       \mathcal H^\lambda_2 f_{\tau_2}\|_{L^q(\Omega)}^q
 &\lesssim_\e (\lambda')^\e K^{2/n}(K'\mu)^{2/n}
                         \|g_1\|_2\|g_2\|_2\\
 &=(\lambda')^\e\lambda^{1/n}\mu^{2/n}
                     \|f_{\tau_1}\|_2\|f_{\tau_2}\|_2 .
 \end{aligned}
\end{equation}
Each cap has $O(1)$ partners. Substituting \eqref{eq:separated} into
\eqref{eq:synthesis} and applying Cauchy--Schwarz therefore gives
\begin{equation}\label{eq:local-goal}
 \Big\|\sum_{\tau_1\sim\tau_2}
   \mathcal H^\lambda f_{\tau_1}\,\mathcal H^\lambda f_{\tau_2}\Big\|_q^q
 \lesssim_\e(\lambda')^\e\lambda^{1/n}\mu^{2/n}\|f\|_2^2 .
\end{equation}
We take $q$-th roots in \eqref{eq:local-goal} and sum over dyadic $K$ in \eqref{eq:mode}.
Since $\sum_{1\le K\le K_0}(\lambda/K^2)^{\e/q}\lesssim_\e\lambda^{\e/q}$,
it follows that
$\|\mathcal H^\lambda f\|_{2q}^{2q}\lesssim_\e\lambda^{1/n+\e}\mu^{2/n}\|f\|_2^2$.
In \eqref{eq:representation} we have $\|f\|_2\lesssim1$ and
$dV_g\sim\lambda^{-n}\,dz$. Summing over the finitely many pieces
and absorbing the errors by \eqref{eq:average}, we obtain
\[
 \|e_\lambda\|_{2q}^{2q}\lesssim_\e \lambda^{dq-n+1/n+\e}\mu^{2/n}
     = \lambda^\e(\lambda^{d/2}\mu)^{2/n}.
\]
This proves \eqref{eq:goal} and hence Theorem~\ref{th:main} by
homogeneity. It remains to prove Proposition~\ref{prop:bil}.

\section{Proof of the bilinear estimate}\label{sec:pair}
We argue by induction on scales. On each cube $B$ we freeze the phase
and apply the induction hypothesis for constant coefficients.
In summing over $B$ we retain the original phase.

Write $\lambda=\rho^2$, $B=B_\rho$ and sum over $B\subset X$.
By \eqref{eq:phase} the map
$\xi\mapsto\phi^\lambda_x(z,\xi)$ is uniformly bi-Lipschitz. Decreasing
$\delta_0$ by a fixed factor, we may assume that the images of the two
supports are also $\delta_0$-separated for every $z$.
Implicit constants may depend on $\delta_0$.

The frequency cutoffs in the induction slightly enlarge the supports.
For the phase $x\cdot\xi+t\psi(\xi)$ and $\rho$ sufficiently large
in terms of $r,\delta_0$, we therefore allow
\[
 \supp f_i\subset\{|\xi|\le r+\rho^{-1}\},\qquad
 \dist(\supp f_1,\supp f_2)\ge\delta_0-\rho^{-1}.
\]
Let $C(\rho)\ge1$ be the least constant such that
\[
 \|\mathcal H_1^\lambda f_1\,\mathcal H_2^\lambda f_2\|_{L^q(X)}^q
 \le C(\rho)(\|f_1\|_2\|f_2\|_2)^{1-2/n}
       \Big(\sum_{B\subset X}m_B(f_1)m_B(f_2)\Big)^{2/n}
\]
for all such $f_1,f_2$ and all $X$ as in Proposition~\ref{prop:bil}
with $I=[-\rho^2,\rho^2]$. We take the bound uniformly over $\psi$
and $a_i$ satisfying the curvature and derivative bounds of
Section~\ref{sec:local} for $|\xi|<2r$. We shall prove
$C(\rho)\lesssim_\e\rho^\e$ for every $\e>0$.

For either type of phase, without any separation assumption, we have
\begin{equation}\label{eq:row}
 \sup_{z\in B}|\mathcal H^\lambda f(z)|^2\lesssim m_B(f),\qquad
 \sum_B m_B(f)\lesssim \rho\|f\|_2^2 .
\end{equation}
The first bound follows from \eqref{eq:slice} and \eqref{eq:sob}
by testing against the conjugate amplitude times a fixed cutoff.
For the second, \eqref{eq:slice} and \eqref{eq:mass-slice} give a bound of
$O(\|f\|_2^2)$ at each of the $O(\rho)$ times $t_B$.
Since $q/2=2/n+(1-2/n)/2$, H\"older and Cauchy--Schwarz give
\begin{equation}\label{eq:crude}
 \begin{aligned}
 \|\mathcal H_1^\lambda f_1\,\mathcal H_2^\lambda f_2\|_{L^q(X)}^q
 &\lesssim \rho^n\sum_B\big(m_B(f_1)m_B(f_2)\big)^{q/2}\\
 &\lesssim \rho^{n+1-2/n}(\|f_1\|_2\|f_2\|_2)^{1-2/n}
      \Big(\sum_B m_B(f_1)m_B(f_2)\Big)^{2/n}.
 \end{aligned}
\end{equation}
This proves \eqref{eq:bil} for bounded $\rho$ and gives
$C(\rho)\lesssim\rho^{n+1-2/n}$ to start the induction.

We now pass from $\rho$ to $\rho'=\rho^2$. Thus $\lambda=(\rho')^2$.
We cover each $B=B_{\rho'}$ by the $O(\rho^n)$ cubes $Q=B_\rho$
of a fixed product grid that meet $B$. Since $B$ has time length
$\rho^2$, we can apply the induction hypothesis on this cover after
localizing the data to $B$. The overlap sum then runs over these $Q$.
On summing in $B$, the bound \eqref{eq:row} for the $L^2$ factors
would cost $(\rho')^{1-2/n}$. To offset this loss we shall estimate
both factors in terms of the mass of the initial data in tubes.

\subsection{Localization and the induction step}\label{sec:freeze}
Fix $B\subset X$ and write $z=z_B+(x',t')$. To freeze the phase at $z_B$, set
$\zeta=\zeta_B(\xi)=\phi^\lambda_x(z_B,\xi)$ and
$\psi_B(\zeta)=\psi(z_B/\lambda,\zeta)$. For either input $f$ we write
\begin{equation}\label{eq:frozen}
 \begin{aligned}
 \phi^\lambda(z,\xi)&=\phi^\lambda(z_B,\xi)
          +x'\cdot\zeta+t'\psi_B(\zeta)+R_B(z,\zeta),\\
 h_B(y)&=(2\pi)^{-d/2}\int
 e^{i\phi^\lambda(z_B,\xi)+iy\cdot\zeta_B(\xi)}f(\xi)\,d\xi .
 \end{aligned}
\end{equation}
Set $a_B(z,\zeta)=e^{iR_B(z,\zeta)}a^\lambda(z,\xi)$ and
\[
 \mathcal H_B g(z)=(2\pi)^{-d/2}\int e^{i(x'\cdot\zeta+t'\psi_B(\zeta))}
                  a_B(z,\zeta)g(\zeta)\,d\zeta .
\]
Changing variables gives $\mathcal H^\lambda f=\mathcal H_B\widehat h_B$
on $B$, with the Jacobian included in $\widehat h_B$. Since
$|z-z_B|\lesssim\rho'=\sqrt\lambda$, Taylor's formula gives
$|\partial_\zeta^\alpha R_B|\lesssim_\alpha1$ and hence
$|\partial_\zeta^\alpha a_B|\lesssim_\alpha1$. In the variable
coefficient case a fixed smooth cutoff to the enlarged frequency
patch, equal to one near $\supp f$, allows us to extend $a_B$ by
zero to $|\zeta|<2r$.

The initial data $h_B$ are independent of $a$ and satisfy
\begin{equation}\label{eq:change}
                      \|h_B\|_{L^2(w_{\rho'})}^2\lesssim m_B(f).
\end{equation}
For $\zeta_B(\xi)=\xi$ this is an equality. In general,
$\langle\widehat h_B,g\rangle=\langle f_{z_B},g\circ\zeta_B\rangle$,
so \eqref{eq:change} follows from \eqref{eq:sob} by the chain rule,
with a fixed cutoff on the enlarged patch.

For $i=1,2$ write $f_i=\sum_\theta f_{i,\theta}$ using a smooth
partition into $1/\rho$-caps whose fixed dilates have bounded overlap.
Omitting zero pieces, let $h_{i,\theta}$ be the data in \eqref{eq:frozen}
for $f_{i,\theta}$. Choose $\xi_\theta\in\supp f_{i,\theta}$ independently
of $B$ and put $v_\theta=-\nabla\psi_B(\zeta_B(\xi_\theta))$.
The velocities on $\theta$ differ by $O(\rho^{-1})$, so the rays from
$y$ stay within $O(\rho)$ of $x'=y+t'v_\theta$ for $|t'|\le\rho'$.

To see which parts of the initial data can contribute to the same
cube $Q$, fix caps $\theta,\theta'$ from opposite inputs. The
$\rho$-tubes about $x'=y+t'v_\theta$ and $x'=y'+t'v_{\theta'}$
can meet only when
\[
 |y-y'-t'(v_{\theta'}-v_\theta)|\le2\rho .
\]
By \eqref{eq:phase}, $|v_{\theta'}-v_\theta|\gtrsim\delta_0$.
Thus the intersection meets only $O(1)$ cubes $Q$. For fixed $y'$,
all possible $y$ lie in a $2\rho$-tube about the line
$y'+\R(v_{\theta'}-v_\theta)$ in the initial plane.

We therefore decompose each $h_{i,\theta}$ according to its mass in
$\rho$-tubes $T$ in the initial plane. For a piece with at most
$O(\nu_i m_B(f_{i,\theta}))$ mass in any one tube, we gain a factor
$\nu_i$ in the sum over $Q$ (Lemma~\ref{lem:meeting}).
We stop at the level
\[
 \nu_0=\rho^{-(n-2)},\qquad
 \nu_0^{2/n}(\rho')^{1-2/n}=1 ,
\]
at which this gain offsets the full loss from \eqref{eq:row}.

For fixed $i,B,\theta$ we work in $|y|\le C\rho'$ with $C$ large.
The error from the complement is estimated in \eqref{eq:recovery}.
By \eqref{eq:change} the total mass in this ball is $O(m_B(f_{i,\theta}))$.
We take dyadic multiples $\nu_i$ of $\nu_0$ in decreasing order,
starting at an empty level $\nu_i\sim1$. For $\nu_i>\nu_0$ we
select $T$ if its unassigned part $Y(T)$ in the ball satisfies
\[
 \int_{Y(T)}|h_{i,\theta}|^2\ge\nu_i m_B(f_{i,\theta}).
\]
We remove this set, called the \emph{shading} of $T$, and repeat
until no such tube remains. By disjointness of the shadings we
select $O(\nu_0^{-1})$ tubes in all.

At level $\nu_i>\nu_0$ let $\mathbb T_{i,\theta}$ be the family of
selected tubes and $Y_{i,\theta}=\bigcup_{T\in\mathbb T_{i,\theta}}Y(T)$.
At $\nu_i=\nu_0$ let $Y_{i,\theta}$ be the remaining set.
After level $2\nu_i$ at most $2\nu_i m_B(f_{i,\theta})$ remains
in any tube. Thus
\begin{equation}\label{eq:rem}
 \begin{aligned}
 \sup_T\int_{T\cap Y_{i,\theta}}|h_{i,\theta}|^2
       &\le 2\nu_i m_B(f_{i,\theta}) &&(\nu_i\ge\nu_0),\\
 \nu_i m_B(f_{i,\theta})\,\#\mathbb T_{i,\theta}
       &\le\int_{Y_{i,\theta}}|h_{i,\theta}|^2 &&(\nu_i>\nu_0).
 \end{aligned}
\end{equation}
We use the first inequality to sum over $Q$ in Lemma~\ref{lem:meeting}
and the second to count the selected tubes in Lemma~\ref{lem:fragments}.

To restore frequency localization, take $\widetilde\chi_\theta$ equal
to one on $\zeta_B(\supp f_{i,\theta})$, supported in its
$(4\rho)^{-1}$-neighborhood and with derivatives of order $j$ bounded by
$C_j\rho^j$. Set
\begin{equation}\label{eq:initial}
 g_{i,B,\nu_i}=\sum_\theta\widetilde\chi_\theta
                        \widehat{\ind_{Y_{i,\theta}}h_{i,\theta}} .
\end{equation}
We write $g_{i,B}=g_{i,B,\nu_i}$ at a fixed level and denote the
frozen operator with amplitude $a_{i,B}$ by $\mathcal H_{i,B}$.

Write $(x_Q,t_Q)$ for the center of $Q$ in the translated coordinates.
For the frozen phase at scale $\rho$ we have
\begin{equation}\label{eq:child}
 \sup_{z\in B\cap Q}|\mathcal H_{i,B}g_{i,B}(z)|^2
 \lesssim m_Q(g_{i,B})
 \lesssim\sum_\theta\int_{Y_{i,\theta}}
              w_\rho(x_Q-y-t_Qv_\theta)|h_{i,\theta}(y)|^2\,dy.
\end{equation}
The first inequality follows from \eqref{eq:row}. By \eqref{eq:phase}
the cutoffs $\widetilde\chi_\theta$ are supported in caps of diameter
$O(\rho^{-1})$ with bounded overlap. Thus \eqref{eq:caps} reduces the
second inequality to a single cap. On $\supp\widetilde\chi_\theta$,
\[
 x_Q+t_Q\nabla\psi_B(\zeta)=x_Q-t_Qv_\theta+O(\rho),
\]
since $|t_Q|\lesssim\rho^2$. By \eqref{eq:pack} we may thus evaluate
the mass at $(x_Q-t_Qv_\theta,0)$. Removing $\widetilde\chi_\theta$
by \eqref{eq:sob} and using \eqref{eq:profile} at time zero gives
\eqref{eq:child}.

Since $\widetilde\chi_\theta=1$ on $\supp\widehat h_{i,\theta}$,
the only error in summing over $\nu_i$ comes from $|y|>C\rho'$.
There $|x_Q-y-t_Qv_\theta|\gtrsim|y|$, so for any $N\ge N_0$,
\[
 \br{(x_Q-y-t_Qv_\theta)/\rho}^{-2N}
 \lesssim_N(\rho')^{-N}w_{\rho'}(y).
\]
The proof of \eqref{eq:child} applies to arbitrary measurable sets
in place of $Y_{i,\theta}$ in \eqref{eq:initial}. We use it on
$\{|y|>C\rho'\}$ with exponent $N$ in the weight at scale $\rho$.
Using \eqref{eq:change} and \eqref{eq:caps} with the original weight
at scale $\rho'$ gives
\begin{equation}\label{eq:recovery}
 \sup_{z\in B}\Big|\mathcal H_i^\lambda f_i(z)-
        \sum_{\nu_i}\mathcal H_{i,B}g_{i,B,\nu_i}(z)\Big|^2
 \lesssim_N (\rho')^{-N}m_B(f_i).
\end{equation}

We now fix $(\nu_1,\nu_2)$ and estimate the overlap sum in the
induction hypothesis.
\begin{lemma}\label{lem:meeting}
Suppose $\dist(\supp f_1,\supp f_2)\ge\delta_0/2$. For each $B\subset X$,
\begin{equation}\label{eq:meeting}
 \sum_{Q:\,Q\cap B\ne\varnothing}m_Q(g_{1,B})m_Q(g_{2,B})
 \lesssim \min\{\nu_1,\nu_2\}\,m_B(f_1)m_B(f_2).
\end{equation}
\end{lemma}

\begin{proof}
Insert \eqref{eq:child} and fix $\theta,\theta'$ from opposite
inputs. For fixed $y'$ put $v=v_{\theta'}-v_\theta$.
Summing first over the spatial centers and then over the distinct
times $t_Q$, we obtain
\[
 \begin{aligned}
 &\sum_Q w_\rho(x_Q-y-t_Qv_\theta)\,
          w_\rho(x_Q-y'-t_Qv_{\theta'})\\
 &\qquad\lesssim\sum_{t_Q}w_\rho(y-y'-t_Qv)
 \lesssim \br{\dist(y,y'+\R v)/\rho}^{1-2N_0}.
 \end{aligned}
\]
For the first bound we use that one of the two arguments has
length at least $|y-y'-t_Qv|/2$ and sum the other weight on the
$\rho$-lattice. The second follows by summation along the line,
since $|v|\gtrsim\delta_0$ and the times are $\rho$ apart.
A tube of radius $2^j\rho$ about this line
is covered by $O(2^{j(d-1)})$ parallel $\rho$-tubes. Hence
\eqref{eq:rem} bounds the integral in $y$ against
$\ind_{Y_{1,\theta}}|h_{1,\theta}|^2$ by $C\nu_1m_B(f_{1,\theta})$.
Integrating in $y'$ by \eqref{eq:change} and summing in the two
caps by \eqref{eq:caps} proves the bound with $\nu_1$.
Interchanging the inputs gives the bound with $\nu_2$.
\end{proof}

For the $L^2$ norms, Plancherel and bounded overlap in \eqref{eq:initial} give
\begin{equation}\label{eq:leveltrivial}
 \sum_B\|g_{i,B}\|_2^2
 \lesssim\sum_{B,\theta}\int_{Y_{i,\theta}}|h_{i,\theta}|^2
 \lesssim\sum_B m_B(f_i)\lesssim \rho'\|f_i\|_2^2 .
\end{equation}
In the second inequality we used \eqref{eq:change} and \eqref{eq:caps},
since $w_{\rho'}\sim1$ on $Y_{i,\theta}$. The last is \eqref{eq:row}.
This suffices at $\nu_i=\nu_0$, since $\rho'=\nu_0^{-2/(n-2)}$.
At higher levels we use the lower bound in \eqref{eq:rem} and
decoupling in the $n-2$ directions transverse to $T$.
The resulting estimate will be proved in Section~\ref{sec:fragments}.

\begin{lemma}\label{lem:fragments}
For $i=1,2$ and every $\e>0$, uniformly in $\nu_i$, we have
\begin{equation}\label{eq:budgets}
 \sum_B\|g_{i,B}\|_2^2
       \lesssim_\e (\rho')^\e\nu_i^{-2/(n-2)}\|f_i\|_2^2 .
\end{equation}
\end{lemma}

\phantomsection\label{sec:induction}
\begin{proof}[Proof of Proposition~\ref{prop:bil} given Lemma~\ref{lem:fragments}]
For the constant coefficient phase, $\zeta_B(\xi)=\xi$ and $R_B=0$.
For variable coefficients the images of the supports under $\zeta_B$
lie in $|\zeta|<r$ and are $\delta_0$-separated. Thus in either case
the images satisfy the support conditions at scale $\rho'$.
Each cutoff in \eqref{eq:initial} enlarges the corresponding support
by at most $(4\rho)^{-1}$. Since $1/\rho'+1/(2\rho)\le1/\rho$,
$g_{1,B},g_{2,B}$ satisfy both conditions at scale $\rho$.
We choose the bounds $C_\alpha$ to include the frozen amplitudes.
The cubes $Q$ meeting $B$ lie in $|t'|\le\rho^2$.
Extending the amplitudes by zero off $B$ preserves the frequency
derivative bounds and leaves $m_Q$ unchanged.

We multiply the expansions in \eqref{eq:recovery}. For each pair
$(\nu_1,\nu_2)$ we apply the estimate at scale $\rho$ on the union
of the cubes $Q$ meeting $B$. By disjointness of the $B$,
\eqref{eq:meeting} and H\"older with exponents $n/2,2n/(n-2),2n/(n-2)$,
\begin{equation}\label{eq:IH}
 \begin{aligned}
 &\Big\|\sum_B \mathcal H_{1,B}g_{1,B}\,\mathcal H_{2,B}g_{2,B}\Big\|_{L^q(X)}^q\\
 &\quad\le C(\rho)\sum_B
           \Big(\sum_Q m_Q(g_{1,B})m_Q(g_{2,B})\Big)^{2/n}
           (\|g_{1,B}\|_2\|g_{2,B}\|_2)^{1-2/n}\\
 &\quad\lesssim C(\rho)\min\{\nu_1,\nu_2\}^{2/n}
       \Big(\sum_B m_B(f_1)m_B(f_2)\Big)^{2/n}
       \prod_{i=1}^2\Big(\sum_B\|g_{i,B}\|_2^2\Big)^{1/2-1/n}.
 \end{aligned}
\end{equation}
By \eqref{eq:budgets} the factor for input $i$ contributes
$\nu_i^{-1/n}$ up to $(\rho')^\e$. Since
$\min\{\nu_1,\nu_2\}^{2/n}(\nu_1\nu_2)^{-1/n}\le1$, we obtain a bound
uniform in both levels. We take $q$-th roots and sum
over the $O((\log\rho')^2)$ pairs of levels by the triangle inequality.

By \eqref{eq:row} and \eqref{eq:recovery} with exponent $2N$,
the error in the product is
$O_N((\rho')^{-N}\sqrt{m_B(f_1)m_B(f_2)})$ on each $B$.
Its contribution is negligible by \eqref{eq:crude}.
For constant coefficients, taking the exponent in \eqref{eq:budgets}
sufficiently small and absorbing the logarithmic loss gives
\[
 C(\rho^2)\le \rho^\e C(\rho)
\]
for every $\e>0$ and all sufficiently large $\rho$.
Dividing by $\rho^{2\e}$ and iterating down to bounded scales gives
$C(\rho)\lesssim_\e\rho^\e$ by \eqref{eq:crude}.
Modulation by $e^{it_0\psi}$ translates the masses in time, so the same
bound holds on any interval of length $O(\rho^2)$ by a finite covering.

For variable coefficients we use this bound for $C(\rho)$ in
\eqref{eq:IH}. Lemmas~\ref{lem:meeting} and~\ref{lem:fragments}
apply to the original phase, so the same summation gives \eqref{eq:bil}.
\end{proof}

\subsection{Mass at a fixed level}\label{sec:fragments}
It remains to prove Lemma~\ref{lem:fragments}. By \eqref{eq:leveltrivial}
we may assume that $\nu_i>\nu_0$ and $\rho$ is sufficiently large
in terms of $n,\e$. We estimate the mass selected at this level
one cap at a time. Write $f=f_{i,\theta}$ and denote by $h_B$ the
corresponding data in \eqref{eq:frozen}. For each $B$ let
$\mathbb T_B$ consist of the tubes selected for this cap at level
$\nu_i$. We claim that
\begin{equation}\label{eq:fragments}
 S:=\sum_B\sum_{T\in\mathbb T_B}\int_{Y(T)}|h_B(v)|^2\,dv
 \lesssim_\e (\rho')^\e\nu_i^{-2/(n-2)}\|f\|_2^2 .
\end{equation}
We normalize $\|f\|_2=1$. By the choice of the shadings in \eqref{eq:rem},
\begin{equation}\label{eq:selected}
 \sum_B\#\mathbb T_B\,m_B(f)\le S/\nu_i .
\end{equation}
We shall prove $S\lesssim_\e(\rho')^\e(S/\nu_i)^{2/n}$ by
transverse decoupling. Solving for $S$ gives \eqref{eq:fragments}
after adjusting $\e$.

The exponent of $\nu_i$ can be seen on the paraboloid.
Let $\psi(\xi)=|\xi|^2/2$ and take $f$ to be an $L^2$-normalized
dilate of a fixed smooth bump to $|\xi|\le1/R$, $\rho\le R\le\rho'$.
For $x_B=0$ and $|t_B|\le R^2$, the functions $R^{d/2}h_B(R\,\cdot)$
have norm one in $L^2$ and are bounded in $\mathcal S(\R^d)$.
Thus $m_B(f)\sim1$, and the largest mass in a $\rho$-tube is
$\sim(\rho/R)^{d-1}$. For $\nu_i\sim(\rho/R)^{d-1}$ the interval
$[-R^2,R^2]$ contains $\sim R^2/\rho'\sim\nu_i^{-2/(n-2)}$ disjoint
intervals of length $\rho'$.

\smallskip\noindent\emph{Rescaling a cap.}
Applying \eqref{eq:rho} to $\theta$ with $K=\rho$, we obtain
\begin{equation}\label{eq:cap}
 y=\phi_\xi^\lambda(x,t,\xi_\theta)/\rho,\qquad s=t/\rho^2,\qquad
 \eta=\rho(\xi-\xi_\theta),\qquad g(\eta)=\rho^{-d/2}f(\xi_\theta+\eta/\rho).
\end{equation}
Here $K'=\rho$, $\lambda'=\rho^2$ and $\|g\|_2=1$. In these
coordinates write $z=(y,s)$ and
$\varphi=\widetilde\phi^{\lambda'}$ as in \eqref{eq:resphase}.
The time interval $I/\rho^2$ has length $O(\rho^2)$. By the
mixed Hessian calculation in Lemma~\ref{lem:rescale} and
\eqref{eq:hamiltonian},
\begin{equation}\label{eq:frame}
 \partial_y\varphi_\eta=I_d+O(\rho^{-1}),\qquad
 \partial_s\varphi_\eta=O(1),
\end{equation}
with the same bounds on the errors after differentiation in $\eta$
on any fixed ball. In particular,
$\partial_y(\varphi-y\cdot\eta)=O(\rho^{-1})$ since $\varphi(z,0)=0$.
For a box $P$ of spatial width $\ell$ centered at $z_P=(y_P,s_P)$,
we write as in \eqref{eq:profile}
\[
 m_P(g)=\|\widehat{g_{z_P}}\|_{L^2(w_\ell)}^2,\qquad
 g_z(\eta)=e^{i\varphi(z,\eta)}g(\eta).
\]
Let $(y_B,s_B)$ be the image of $z_B$ under \eqref{eq:cap}.
Linearizing $v\cdot\zeta_B(\xi)$ at $\xi_\theta$ in \eqref{eq:frozen}
gives the change of variables
\[
 y=y_B+(\partial_\xi\zeta_B(\xi_\theta))^\top v/\rho,\qquad
 dy\sim\rho^{-d}\,dv .
\]
If $\ell=1$ and $|y_P-y|+|s_P-s_B|\lesssim1$, then
\begin{equation}\label{eq:fourier-compare}
 \rho^d|h_B(v)|^2\lesssim m_P(g),\qquad |v|\le C\rho'.
\end{equation}
In fact, by \eqref{eq:cap} and \eqref{eq:frame} the phase in $h_B(v)$
differs from $\varphi(z_P,\eta)$ by a constant in $\eta$ and an error of size
\[
 O\big(|v|/\rho^2+|y-y_B|/\rho+|y-y_P|+|s_B-s_P|\big)=O(1)
\]
with all its $\eta$-derivatives. The first two terms come from the
linearization and the variation of $\varphi-y\cdot\eta$ in $y$.
The last two account for moving to the center of $P$.
Thus $\rho^{d/2}h_B(v)$ is the integral of $g_{z_P}$ against a uniformly
smooth function on a fixed ball. This gives \eqref{eq:fourier-compare}
by \eqref{eq:sob} at scale one.

Let $I_B$ be the unit interval centered at $s_B$. We still write
$Y(T)$ for the image of the shading under the affine map $v\mapsto y$,
crossed with $I_B$. Its spatial projection lies within
$O(1)$ of a line segment of length $O(\rho)$ in $|y-y_B|\lesssim\rho$.
The shadings have bounded overlap. They are disjoint for fixed $B$,
and at each time $s_B$ the centers $y_B$ are $\gtrsim\rho$ apart by
\eqref{eq:cap} and \eqref{eq:phase}. Distinct intervals $I_B$ have
disjoint interiors.

\smallskip\noindent\emph{The intermediate scales.}
The $1/\rho$-caps in Section~\ref{sec:freeze} are adapted to the time
length $\rho^2$ of a single $B$. After \eqref{eq:cap} this time interval
has length one, but the centers $s_B$ range over an interval of length
$O(\rho^2)$. To sum \eqref{eq:fourier-compare} over the shadings we
pass from unit boxes to successively larger parabolic boxes.
For each family of nearly parallel segments we apply Plancherel
in the direction of a fixed segment and decouple in the $n-2$
transverse directions.

Fix a large integer $J=J(n,\e)$ and take $D$ dyadic with
$D\le\rho^{1/J}<2D$. We use $J$ scales, with $\ell_0$ denoting the largest,
\[
 \ell=D^j\quad (j=0,\ldots,J-1),\qquad
 \ell_0=D^{J-1}\sim_J\rho/D .
\]
We divide the pairs $(B,T)$ into $O(D^{d-1})$ families of angular
diameter $O(D^{-1})$ and fix one contributing $\gtrsim D^{1-d}S$
to \eqref{eq:fragments}. Rotating $y$ and $\eta$ together, we may
assume that the segments in this family make angle $O(D^{-1})$ with
$e_1$. Let $N(U)$ count the pairs $(B,T)$ in this family for which
$Y(T)\cap U\ne\varnothing$.

At each step from $\ell$ to $R=D\ell$ we subdivide the frequency
cubes of side $1/\ell$ into cubes of side $1/R$. Stopping at
$R=\ell_0$ ensures that $D^2\ell=DR\le D^J\le\rho$ at every step,
as required to freeze the phase in Section~\ref{sec:dec}.
As in the Whitney decomposition, we use a smooth partition of unity
on the $\tfrac54$-dilates of the finest cubes, with derivatives of
order $k$ bounded by $C_k\ell_0^k$. For a larger cube $\tau$ we sum
the pieces in $\tau$ to define $g_\tau$.

For $\tau$ of side $1/\ell$ centered at $b$, write
$y_b(z)=\varphi_\eta(z,b)$.
Let $\mathcal P_\tau$ be a product grid of boxes $P$ of spatial
side $\ell$ and time length $\ell^2$ in the coordinates $(y_b,s)$.
We take their centers in these coordinates.
For $z,z'\in Y(T)$, \eqref{eq:frame} gives
\begin{equation}\label{eq:shading}
 y_b(z)-y_b(z')=y-y'+O(1),
\end{equation}
since $|y-y'|\lesssim\rho$ and $|s-s'|\le1$. Thus in every such tiling
each $Y(T)$ meets $O(\rho/\ell)$ boxes.

For $P\in\mathcal P_\tau$ and $z\in P$, the $\eta$-gradient of
$\varphi(z,\cdot)-\varphi(z_P,\cdot)$ at $b$ is $O(\ell)$ and the
higher derivatives are $O(|z-z_P|)=O(\ell^2)$. Thus, as in
\eqref{eq:pack}, we may evaluate the mass anywhere in $P$,
\begin{equation}\label{eq:window}
 m_P(g_\tau)\sim\|\widehat{(g_\tau)_z}\|_{L^2(w_\ell)}^2,\qquad z\in P .
\end{equation}
At the largest scale we can sum these masses in two ways, either
once per box or once for each shading meeting the box. The latter
sum involves $S/\nu_i$ by \eqref{eq:selected}. Since we need the
power $2/n$ of $S/\nu_i$, we consider at each scale
\begin{equation}\label{eq:mass-scale}
 M_\ell=\sum_\tau\sum_{P\in\mathcal P_\tau}
                 m_P(g_\tau)N(P)^{2/n}.
\end{equation}
Since $\ell_0^2=o(\rho^2)$, every box meeting a shading, together
with its fixed dilates, lies in the enlarged time interval in \eqref{eq:phase}.

At scale one, apply Cauchy--Schwarz to the $O(1)$ terms in
$g=\sum_\tau g_\tau$. For each term use \eqref{eq:fourier-compare}
on the box $P\in\mathcal P_\tau$ containing $(y,s)$, $s\in I_B$.
By \eqref{eq:frame} these boxes have bounded diameter and $|P|\sim1$.
Integrating over the shadings in the chosen family and using their
bounded overlap, $dy\sim\rho^{-d}\,dv$ and $|I_B|=1$, we obtain
\begin{equation}\label{eq:dual}
 S\lesssim D^{d-1}\sum_\tau
 \sum_{\substack{P\in\mathcal P_\tau\\N(P)>0}}m_P(g_\tau)
 \lesssim D^{d-1}M_1 .
\end{equation}

At the largest scale $\ell=\ell_0$ we first sum without the
multiplicity $N(P)$. At a fixed time $s=s_P$ the spatial sections of
the boxes for $\tau$ are disjoint and have volume $\sim\ell^d$.
Averaging \eqref{eq:window} over these sections and using
\eqref{eq:mass-slice} with $w_\ell$ gives
$\sum_{P:\,s_P=s}m_P(g_\tau)\lesssim\|g_\tau\|_2^2$.
Since the centers $s_P$ are spaced $\ell^2$ apart in an interval of
length $O(\rho^2)$,
\[
 \sum_\tau\sum_{P:\,N(P)>0}m_P(g_\tau)
 \lesssim(\rho/\ell)^2\sum_\tau\|g_\tau\|_2^2
 \lesssim(\rho/\ell)^2.
\]

Next count each box once for each shading meeting it. If
$z\in P\cap Y(T)$ for $T\in\mathbb T_B$, then
\[
 m_P(g_\tau)\lesssim m_B(f_\tau),
\]
where $f_\tau$ corresponds to $g_\tau$ under \eqref{eq:cap}.
By \eqref{eq:window} we may evaluate the mass at $z$ and increase
the weight from $w_\ell$ to $w_\rho$. As $|z-(y_B,s_B)|\lesssim\rho$,
the bound follows from \eqref{eq:slice} and \eqref{eq:compare}.
Each shading meets $O(\rho/\ell)$ boxes for fixed $\tau$. The frequency
cubes for $f_\tau$ have side $1/(\rho\ell)\ge1/\rho'$, and the cutoffs have derivatives of
order $k$ bounded by $C_k(\rho\ell_0)^k\le C_k(\rho')^k$.
Hence \eqref{eq:caps} and \eqref{eq:selected} give
\[
 \sum_{\tau,P}m_P(g_\tau)N(P)
 \lesssim\frac{\rho}{\ell}\sum_B\#\mathbb T_B\sum_\tau m_B(f_\tau)
 \lesssim\frac{\rho}{\ell}\sum_B\#\mathbb T_B\,m_B(f)
 \le\frac{\rho}{\ell}\frac{S}{\nu_i}.
\]
Interpolating these two bounds by H\"older in \eqref{eq:mass-scale} gives
\begin{equation}\label{eq:point}
 M_{\ell_0}\lesssim
 (\rho/\ell_0)^{2-2/n}(S/\nu_i)^{2/n}.
\end{equation}

To pass from \eqref{eq:dual} to \eqref{eq:point} we use the following
estimate, proved in Section~\ref{sec:dec}.

\begin{lemma}\label{lem:step}
For each of the above families, with $M_\ell$ as in \eqref{eq:mass-scale},
\begin{equation}\label{eq:step}
 M_\ell\lesssim_J D^{1/J} M_R,\qquad
 R=D\ell,\quad \ell=1,D,\ldots,D^{J-2}.
\end{equation}
\end{lemma}

\begin{proof}[Proof of Lemma~\ref{lem:fragments} given Lemma~\ref{lem:step}]
We iterate \eqref{eq:step} $J-1$ times. By \eqref{eq:dual}
and \eqref{eq:point},
\[
 S\lesssim D^{d-1} M_1\lesssim_J D^d M_{\ell_0}
 \lesssim_J D^{d+2}(S/\nu_i)^{2/n},
\]
since $\rho/\ell_0\sim_J D$. Thus
$S\lesssim_J D^{n(d+2)/(n-2)}\nu_i^{-2/(n-2)}$.
As $D\le\rho^{1/J}$, we obtain \eqref{eq:fragments} by taking $J$
large enough in terms of $n,\e$. Restoring $\|f_{i,\theta}\|_2^2$
and summing in $\theta$ gives \eqref{eq:budgets} by
\eqref{eq:leveltrivial} and bounded overlap.
\end{proof}

\subsection{Transverse decoupling}\label{sec:dec}
To prove Lemma~\ref{lem:step}, fix a frequency cube $\sigma$ of side
$1/\ell$ centered at $b$. Write $P\in\mathcal P_\sigma$ for a box at
scale $\ell$ and $P'\in\mathcal P_\tau$ for a box at scale $R=D\ell$,
where $\tau$ is a child of $\sigma$. In the $(y_b,s)$ coordinates,
group $D$ consecutive boxes $P$ along $e_1$ into a row $L$ of length
$R$, transverse width $\ell$ and time length $\ell^2$. Divide the grid
into blocks of $D^2$ boxes in each direction, keeping each row in one
block. On each block we shall prove
\[
 \sum_L N(L)^{2/n}\sum_{P\subset L}m_P(g_\sigma)
 \lesssim_J D^{1/J}
 \sum_{\tau\subset\sigma}\sum_{P'\in\mathcal P_\tau}
                  m_{P'}(g_\tau)N(P')^{2/n},
\]
where $L$ runs over the rows in the block and $P'$ over the boxes
meeting it. Since $N(P)\le N(L)$ for $P\subset L$, it suffices for
\eqref{eq:step} to check that each $P'$ meets only $O(1)$ blocks.
Let $b_\tau$ be the center of $\tau$. For $z,z'\in P'$ we have
$|s-s'|\le R^2$ and $|z-z'|\lesssim R^2$ by \eqref{eq:frame}.
Differentiating \eqref{eq:frame} in $\eta$ gives
\[
 |y_b(z)-y_b(z')|
 \lesssim R+|b-b_\tau|\,|z-z'|
 \lesssim R+R^2/\ell\lesssim D^2\ell .
\]
The bounds $R^2$ and $D^2\ell$ are the time length and spatial
width of a block.

\begin{figure}[t]
\centering
\begin{tikzpicture}[x=.48cm,y=.48cm,>=Latex,font=\small,line cap=round]
 \fill[blue!4] (6,.5) rectangle (14,8.5);
 \fill[black!18] (0,3) rectangle (16,4) (8,4) rectangle (16,5);
 \foreach \k in {0,...,9} \draw[black!35,line width=.34pt] (0,\k)--(24,\k);
 \foreach \k in {0,8,16,24} \draw[black!50,line width=.48pt] (\k,0)--(\k,9);
 \draw[black!75,line width=.6pt] (0,3) rectangle (8,4)
   (8,3) rectangle (16,5) (8,4)--(16,4);
 \node at (.82,3.5) {$L$};
 \draw[<->] (0,9.65)--node[above] {$R$} (8,9.65);
 \draw[<->] (-.6,3)--node[left] {$\ell$} (-.6,4);
 \draw[blue!68!black,line width=.87pt] (6,.5) rectangle (14,8.5);
 \node[blue!68!black] at (13,7.5) {$P'$};
 \draw[->] (6,3.5)--(22.8,3.5) node[right,inner sep=1pt] {$e_1$};
 \draw (19.5,3.5) arc[start angle=0,end angle={atan(1/8)},radius=6.48cm];
 \node[fill=white,inner sep=1pt] at (21.4,4.46) {$O(D^{-1})$};
 \draw[black!70,densely dashed] (14,4.5)--(16.65,4.5);
 \draw[<->] (16.65,3.5)--(16.65,4.5)
   node[midway,right=3pt,fill=white,inner sep=1pt] {$O(\ell)$};
 \draw[orange!65!black,dashed,line width=.6pt] (0,2.75)--(24,5.75);
 \begin{scope}[shift={(0,2.75)},rotate={atan(1/8)}]
  \foreach \l/\r in {1.45/3.7,4.7/8.5,9.15/10.9,11.8/14.55,15.5/18.95,20.2/23.4}
    \fill[orange!80!black] (\l,-.165) rectangle (\r,.165);
 \end{scope}
 \node[text=orange!55!black] at (3.1,2.43) {$Y$};
\end{tikzpicture}
\caption{A spatial slice for a quadratic phase. The transverse displacement
of $Y$ in $P'$ is $O(R/D)=O(\ell)$, so $Y\cap P'$ meets only $O(1)$
rows, shown in gray.}
\label{fig:rows}
\end{figure}
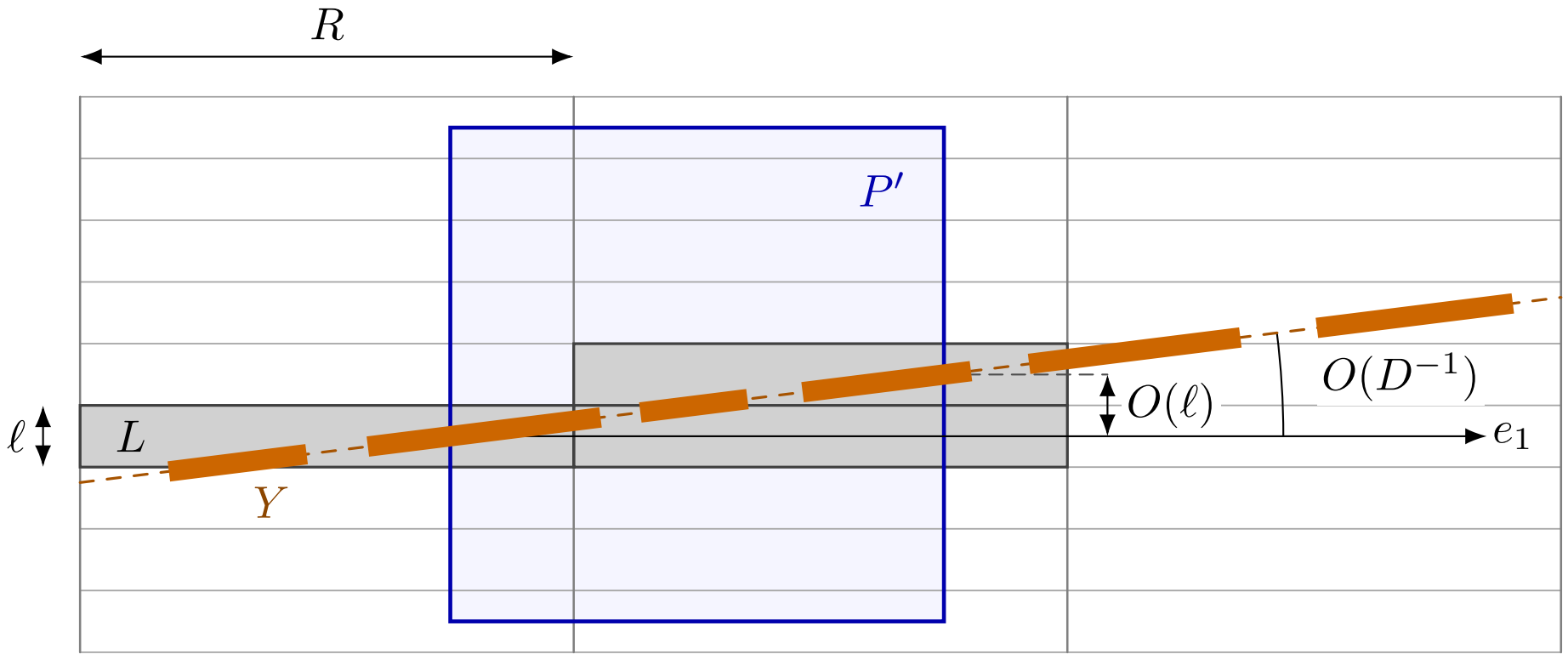

For each shading $Y$, the set $Y\cap P'$ meets only $O(1)$
\emph{rows} (Figure~\ref{fig:rows}). For $z,z'\in Y\cap P'$,
\eqref{eq:shading} gives
\[
 y_b(z)-y_b(z')=y-y'+O(1)
               =y_{b_\tau}(z)-y_{b_\tau}(z')+O(1).
\]
Thus $|y-y'|\lesssim R$. The spatial projection of $Y$ lies within
$O(1)$ of a line making angle $O(1/D)$ with $e_1$. Hence the
transverse displacement in $y_b$ is $O(1+R/D)=O(\ell)$, which
proves the assertion since $|s-s'|\le1$.

\smallskip\noindent\emph{Freezing the phase on a block.}
Fix a block meeting a shading. Denote its center by $z_0=(y_0,s_0)$
and write
\[
      x=\frac{y_b(z)-y_b(z_0)}\ell,\qquad
      t=\frac{s-s_0}{\ell^2},\qquad \beta=\ell(\eta-b).
\]
The block becomes a cube $B_{D^2}$ centered at the origin. We keep
the letters $P$ and $L$ for the resulting unit cubes and rows.
On a fixed dilate of $B_{D^2}$ we have
\begin{equation}\label{eq:quad}
 \varphi(z,\eta)-\varphi(z,b)-\varphi(z_0,\eta)+\varphi(z_0,b)
       =x\cdot\beta+t\Psi(\beta)+O(1)
\end{equation}
with all $\beta$-derivatives, where $\Psi$ is a uniformly definite
quadratic form. To see this, compose the rescaling with \eqref{eq:cap}.
Up to rotation and translation this gives \eqref{eq:rho} with
$K=\rho \ell$ and $\xi_0=\xi_\theta+b/\rho$. The new parameter is
$(\rho/\ell)^2$. Since $\ell\le D^{J-2}$, the side $D^2$ is at most $\rho/\ell$.
Thus freezing at the center as in \eqref{eq:frozen} gives an
error $O(D^4\ell^2/\rho^2)=O(1)$.
The coefficient of $x$ is $\beta+O(K^{-1})$ by the mixed Hessian
calculation after \eqref{eq:resphase}. In \eqref{eq:hamiltonian}
the rescaled Hamiltonian vanishes to second order at zero and its
third and higher derivatives are $O(K^{-1})$. Thus the coefficient
of $t$ is $\Psi(\beta)+O(K^{-1})$, where $\Psi$ is the quadratic
part of this Hamiltonian at the center. Both replacements cost
$O(D^2/K)=O(1)$.

For data supported in $\tfrac54\sigma$ we write
\[
 \widetilde g_\sigma(\beta)
 =\ell^{-d/2}e^{i\varphi(z_0,b+\beta/\ell)}g_\sigma(b+\beta/\ell)
\]
and define $\widetilde g_\tau$ in the same way. In the $\beta$
variables we still write $\tau$ for the child cube, now of side
$1/D$ and center $\beta_\tau$. As in \eqref{eq:compare}, the
weight $w_\ell$ becomes $w_1$.
By \eqref{eq:sob} we may insert or remove the exponential of the
error in \eqref{eq:quad} in computing the mass. Thus, averaging
\eqref{eq:window} over the unit cube $P$ in $(x,t)$, we obtain
\begin{equation}\label{eq:frozen-mass}
 m_P(g_\sigma)\sim\int w_1(u)\int_P
     |\F(e^{it\Psi}\widetilde g_\sigma)(u-x)|^2\,dx\,dt\,du .
\end{equation}

For $P'\in\mathcal P_\tau$ the width $R$ becomes $D$.
Differentiating \eqref{eq:quad} at $\beta_\tau=\ell(b_\tau-b)$ gives
\begin{equation}\label{eq:boxes}
 \frac{y_{b_\tau}(z)-y_{b_\tau}(z_0)}\ell
       =x+t\nabla\Psi(\beta_\tau)+O(1)
\end{equation}
throughout the block. Thus $P'$ has time length $D^2$ and its
transverse coordinates $x+t\nabla\Psi(\beta_\tau)$ lie in a cube
of side $D$ up to an $O(1)$ error.

\smallskip\noindent\emph{Orthogonality along the rows.}
The rows $L$ now have dimensions $D\times1\times\cdots\times1$
and are parallel to the $x_1$-axis. We group the children $\tau$
into strips $\kappa$ of width $1/D$ in $\beta_1$ and put
$g_\kappa=\sum_{\tau\subset\kappa}g_\tau$.
By Plancherel in $x_1$, for every $N$,
\begin{equation}\label{eq:long}
 \sum_{P\subset L}m_P(g_\sigma)
 \lesssim_N \sum_{k\in\mathbb Z}\br k^{-N}
 \sum_\kappa\sum_{P\subset L}m_P(e^{ikR\eta_1}g_\kappa).
\end{equation}
In \eqref{eq:frozen-mass} we majorize the characteristic function of
the length $D$ interval in $x_1$ by a Schwartz function adapted to
this interval with Fourier support in $[-1/D,1/D]$. For fixed $u,t$
and $x_2,\ldots,x_d$, only strips within $O(1/D)$ of one another
interact. By Cauchy--Schwarz it therefore suffices to sum the
weighted integrals for individual strips.
On $L+kDe_1$ the majorant is $O_N(\br k^{-N})$. We translate the
integral for the quadratic phase back to $L$ before applying \eqref{eq:frozen-mass}
again. This gives the modulation $e^{ikD\beta_1}$, which equals
$e^{ikR\eta_1}$ up to a constant of modulus one.

For dyadic $a\ge1$ let $X$ be the union of the rows in this block
with $a\le N(L)<2a$. Summing \eqref{eq:long} over these rows, we get
\begin{equation}\label{eq:rows}
 \sum_{L\subset X} N(L)^{2/n}\sum_{P\subset L}m_P(g_\sigma)
 \lesssim_N a^{2/n}
 \sum_{k\in\mathbb Z}\br k^{-N}
 \sum_\kappa\sum_{P\subset X}m_P(e^{ikR\eta_1}g_\kappa).
\end{equation}
Only $O_J(\log D)$ values of $a$ occur. Indeed, at each of the
$O(\rho^2)$ times $s_B$, the part of the original row over $I_B$
has spatial diameter $O(R)$ by \eqref{eq:frame}. Since $R\le\rho$
and the centers $y_B$ are $\gtrsim\rho$ apart, only $O(1)$ cubes
$B$ contribute at that time. By \eqref{eq:change} and \eqref{eq:rem}
each contributes $O(\nu_i^{-1})$ tubes, so $N(L)\lesssim\rho^2/\nu_i\le\rho^n$.

Within a strip we decouple in the $n-2$ directions transverse to
the rows. Kim's weighted $L^2$ estimate for the quadratic phase
in \eqref{eq:frozen-mass} involves the volume of $X$ in a wave
packet tube divided by $D$. Since each row has volume $D$, we
can estimate this quotient by counting rows as in Figure~\ref{fig:rows}.

\begin{lemma}\label{lem:strip}
Fix the shadings, $X$ and a strip $\kappa$. Let
$g_\kappa=\sum_{\tau\subset\kappa}g_\tau$, where the $g_\tau$ are
arbitrary $L^2$ functions supported in $\tfrac54\tau$ in the $\eta$
variables. Then for every $\e>0$,
\begin{equation}\label{eq:dec}
 a^{2/n}\sum_{P\subset X}m_P(g_\kappa)
 \lesssim_\e D^\e
 \sum_{\tau\subset\kappa}\sum_{P'\in\mathcal P_\tau}
             m_{P'}(g_\tau)N(P')^{2/n},
\end{equation}
where the sum is over $P'$ meeting the block.
\end{lemma}

\begin{proof}
We use \eqref{eq:frozen-mass} with $g_\kappa$ in place of $g_\sigma$
and sum over $P\subset X$. For $\tau\subset\kappa$ let $\mathbb T_\tau$
consist of the tubes
\[
 T=\{(x,t): |x+t\nabla\Psi(\beta_\tau)-v|\le D,\quad |t|\le 2D^2\},
 \qquad v\in cD\mathbb Z^d,
\]
where $c>0$ is a small dimensional constant. Take $\chi\in\mathcal S(\R)$
with Fourier support near zero and $|\chi|\ge1$ on $[-2,2]$.
For fixed $u$ the wave packet decomposition is
\[
 \chi(t/D^2)\F(e^{it\Psi}\widetilde g_\tau)(u-x)
   =\sum_{T\in\mathbb T_\tau}c_T(u)F_T(x,t),\qquad
 c_T(u)=D^{d/2}(\F\widetilde g_\tau)(u-v).
\]
To see this, expand $e^{-iu\cdot\beta}\widetilde g_\tau$ in a Fourier series
on the cube of side $2\pi/(cD)$ centered at $\beta_\tau$, and multiply
by a smooth cutoff $\widetilde\chi_\tau$ adapted to $2\tau$ and equal
to one on $\tfrac54\tau$. Up to a fixed constant the packets satisfy
\[
 \widehat F_T(\beta,\omega)
 =D^{d/2+2}e^{-iv\cdot\beta}\widetilde\chi_\tau(\beta)
          \widehat\chi\big(D^2(\omega-\Psi(\beta))\big).
\]
Thus $\|F_T\|_2^2\sim D^2$ and $\widehat F_T$ is supported in an
$O(D^{-2})$-neighborhood of the graph of $\Psi$ over $2\tau$.
Integration by parts gives, for $|t|\le 2D^2$,
\[
 |F_T(x,t)|\lesssim_N D^{-d/2}
       \br{(x+t\nabla\Psi(\beta_\tau)-v)/D}^{-N}.
\]
The time cutoff gives rapid decay for $|t|\gg D^2$.

Since $\nabla\Psi$ is linear and invertible and $\beta_1$ varies by
$O(D^{-1})$ on $\kappa$, the normals $(-\nabla\Psi(\beta_\tau),1)$
lie within $O(D^{-1})$ of a common $(n-1)$-plane through the origin.
We may therefore apply Kim's weighted estimate~\cite{Kim} at scale
$D^2$ with $m=n-1$. It follows from the refined decoupling estimate
of Du--Ou--Ren--Zhang~\cite{DORZ}, which uses Bourgain--Demeter
decoupling~\cite{BD} in dimension $n-1$ in this case.
For $\delta>0$ sufficiently small in terms of $\e$ and any collection
$\mathbb T$ of these packets with $D^{\delta/2}T\cap X\ne\varnothing$,
we obtain
\begin{equation}\label{eq:kim}
 \Big\|\sum_{T\in\mathbb T}c_T(u)F_T\Big\|_{L^2(X)}^2
 \lesssim_\e D^{\e/4}
 \Big(\max_{T\in\mathbb T}\frac{|X\cap D^\delta T|}{D}\Big)^{2/n}
 \sum_{T\in\mathbb T}|c_T(u)|^2 .
\end{equation}
After reflection if necessary, the graph is uniformly elliptic.
The tubes $T$ are comparable to the boxes dual to the caps.
Splitting into $O(1)$ families accounts for the fixed cap dilates
and the overlap of the tubes in each direction. With dilation $D^{3\delta/4}$ in Kim's
estimate, the enlarged tubes on the block lie between $D^{\delta/2}T$
and $D^\delta T$. The normalization follows from
\[
 D^2\Big(\frac{|X\cap D^\delta T|}{D^{d+2}}\Big)^{2/n}
       =\Big(\frac{|X\cap D^\delta T|}{D}\Big)^{2/n}.
\]

For these tubes $1\lesssim|X\cap D^\delta T|\lesssim D^{d+2+d\delta}$
since $X$ is a union of unit cubes. Grouping them by the dyadic
values of $|X\cap D^\delta T|$, we apply \eqref{eq:kim} to each
group and Cauchy--Schwarz over the $O(\log D)$ groups. Integration
against $w_1(u)\,du$ bounds their contribution to
$\sum_{P\subset X}m_P(g_\kappa)$ by
\[
 C_\e D^{\e/2}\sum_{\tau\subset\kappa}\sum_{T\in\mathbb T_\tau}
 \Big(\frac{|X\cap D^\delta T|}{D}\Big)^{2/n}
 \|c_T\|_{L^2(w_1)}^2 .
\]

For the remaining packets fix $\tau$ and $(x,t)\in X$. Choose
$T_0\in\mathbb T_\tau$ containing $(x,t)$, with center $v_0$ at
time zero. If
$D^{\delta/2}T\cap X=\varnothing$, then $|v-v_0|\gtrsim D^{1+\delta/2}$.
Since $c_T(u)=c_{T_0}(u+v_0-v)$,
\[
 \|c_T\|_{L^2(w_1)}
 \lesssim\br{v-v_0}^{N_0}\|c_{T_0}\|_{L^2(w_1)}.
\]
By the decay of $F_T$ the sum of $|F_T(x,t)|\br{v-v_0}^{N_0}$
over these $T$ is $O_{N,\delta}(D^{-N})$ for every $N$. Thus the
remaining contribution satisfies the same bound. Indeed, the term
for $T_0$ on the right has $|X\cap D^\delta T_0|\gtrsim1$, and
the rapid decay absorbs the sum over $O(D^{d-1})$ caps and the
factor $|X|\le D^{2n}$ from integration.

\smallskip\noindent\emph{Returning to the boxes $P'$.}
Fix $T\in\mathbb T_\tau$ and let $P'$ range over the boxes in
$\mathcal P_\tau$ meeting $CD^\delta T\cap B_{D^2}$ for a large
fixed $C$. For every such box,
\begin{equation}\label{eq:coeff}
 \|c_T\|_{L^2(w_1)}^2
 \lesssim\|(\F\widetilde g_\tau)(\cdot-v)\|_{L^2(w_D)}^2
 \lesssim D^{2N_0\delta}m_{P'}(g_\tau).
\end{equation}
For the first inequality we test $e^{i(v-u)\cdot\beta}\widetilde g_\tau$
against $D^{d/2}\widetilde\chi_\tau$ in \eqref{eq:sob} at width $D$. This gives
\[
 |c_T(u)|^2\lesssim\int w_D(y-u)
                 |(\F\widetilde g_\tau)(y-v)|^2\,dy .
\]
We integrate against $w_1(u)$ and use $w_1*w_D\lesssim w_D$.

For the second inequality, evaluate the mass at
$(x,t)\in P'\cap CD^\delta T\cap B_{D^2}$ by \eqref{eq:window}.
Since $R=D\ell$, the rescaled weight is $w_D$.
On $2\tau$ we have $|x+t\nabla\Psi(\beta)-v|\lesssim D^{1+\delta}$
since $|t|\lesssim D^2$ and $|\beta-\beta_\tau|\lesssim D^{-1}$.
Thus each scaled derivative $D^{-1}\partial_\beta$ of
$e^{i((v-x)\cdot\beta-t\Psi(\beta))}$ costs $O(D^\delta)$.
Applying \eqref{eq:sob} with $N_0$ derivatives and squaring gives
the factor $D^{2N_0\delta}$ in \eqref{eq:coeff}.

For the same boxes we have
\begin{equation}\label{eq:row-count}
 \frac aD|X\cap D^\delta T|
 \le\sum_{\substack{L\subset X\\L\cap D^\delta T\ne\varnothing}}N(L)
 \lesssim\sum_{P'}N(P').
\end{equation}
The first inequality follows from $|L|=D$ and $N(L)\ge a$.
For the second, every row meeting $D^\delta T$ lies in
$CD^\delta T$ since it has length $D$ and time length one.
Each incidence of a shading $Y$ with such a row therefore gives
a box $P'$ containing a point of $Y\cap L$. By the geometric observation
at the beginning of this subsection, each pair $(Y,P')$ is counted
only $O(1)$ times.

Combining \eqref{eq:coeff} and \eqref{eq:row-count} and using $2/n<1$,
we obtain
\[
 \Big(\frac{a|X\cap D^\delta T|}{D}\Big)^{2/n}\|c_T\|_{L^2(w_1)}^2
 \lesssim D^{2N_0\delta}\sum_{P'}m_{P'}(g_\tau)N(P')^{2/n}.
\]
For each $\tau$ and $P'$ the possible $v\in cD\mathbb Z^d$ lie
in a ball of radius $O(D^{1+\delta})$ by \eqref{eq:boxes}.
Thus each $P'$ occurs $O(D^{d\delta})$ times.
Summing in $T$ and $\tau$ and taking $(2N_0+d)\delta\le\e/2$
proves \eqref{eq:dec}.
\end{proof}

\begin{proof}[Conclusion of the proof of Lemma~\ref{lem:step}]
We return to \eqref{eq:rows} and apply \eqref{eq:dec} with exponent
$\e/2$ to $e^{ikR\eta_1}g_\tau$.
The modulation translates the Fourier transform by $kR e_1$,
and the width of $P'$ is $R$. Hence
$w_R(u+kRe_1)\lesssim\br k^{2N_0}w_R(u)$ gives
\[
 m_{P'}(e^{ikR\eta_1}g_\tau)
 \lesssim \br k^{2N_0}m_{P'}(g_\tau).
\]
For $N>2N_0+1$ we can sum in $k$ in \eqref{eq:rows}. Summing over
$a$ costs $O_J(\log D)\lesssim_{\e,J}D^{\e/2}$. Each child belongs
to one strip and each $P'$ meets $O(1)$ blocks. Hence summing over
the strips, blocks and $\sigma$ gives $M_\ell\lesssim_{\e,J}D^\e M_R$.
Taking $\e=1/J$ proves \eqref{eq:step}.
\end{proof}

\section{Optimal powers in the Kakeya--Nikodym estimates}\label{sec:sharp}

Interpolation gives the two endpoints of \eqref{eq:lower}. To prove
that these bounds are jointly sharp we test \eqref{eq:family} at the
two extreme rates in \eqref{eq:average} and, when $n\ge3$, at the
intermediate rate $\eta=1/4$.

\phantomsection\label{sec:interpolation}
\begin{proof}[Proof of Theorem~\ref{th:powers}]
Interpolating \eqref{eq:main} with $L^2$ and with \eqref{eq:sogge}
at $p_c$ gives \eqref{eq:family} for $(\sigma(p),\beta(p))$ when
$2\le p\le p_c$. For $p\ge p_c$ this is just \eqref{eq:sogge}.

To reach $\beta=1-2/p$ for $p>p_{\mathrm{KN}}$ we use Sogge's
localized estimate~\cite{Sogge2017Localized} at $p=\infty$,
\begin{equation}\label{eq:sup}
 |e_\lambda(x)|\lesssim r^{-1/2}\lambda^{d/2}
       \|e_\lambda\|_{L^2(\mathcal N_{2r}(x))},\qquad
       \lambda^{-1}\le r<\operatorname{inj}(M).
\end{equation}
For large $\lambda$ take $2r=\lambda^{-1/2}$. Since the ball lies
in any tube whose axis passes through $x$, we obtain
$\|e_\lambda\|_\infty\lesssim\lambda^{n/4}\|e_\lambda\|_{\KN{\lambda}}$.
Interpolating with \eqref{eq:main} gives \eqref{eq:ratio} for
$\beta=1-2/p$. For $n\ge3$, taking weighted geometric means at
fixed $p$ gives the whole segment \eqref{eq:lower}. For bounded $\lambda$
we use \eqref{eq:sogge} and \eqref{eq:average}.

\phantomsection\label{sec:poles}
To prove sharpness we show that \eqref{eq:family} implies
\begin{equation}\label{eq:faces}
 \alpha\ge\sigma(p),\qquad
 \alpha-\frac{\beta}{4}\ge\frac d2-\frac np,\qquad
 \alpha-\frac{d\beta}{4}\ge
 \left(\frac n4-\frac{n+2}{2p}\right)_+ .
\end{equation}
Let $F$ be a spherical harmonic of degree $m$ on $S^n$, with
$\|F\|_2\sim1$. Here $\lambda=\sqrt{m(m+d)}\sim m$ and we put
$\delta=\lambda^{-1/2}$. If $\sup_T\|F\|_{L^2(T)}=m^{-\eta+o(1)}$
and $\|F\|_p\gtrsim m^a$, then \eqref{eq:family} forces
$\alpha-\eta\beta\ge a$ for either sign of $\beta$.

\smallskip\noindent\emph{One pole.}
Let $Z_z$ be the real $L^2$-normalized zonal harmonic of degree $m$
with pole $z$ and $Z_z(z)>0$.
By the reproducing kernel formula and the Darboux--Szeg\H{o} estimate
\cite{SoggeConcentration},
\begin{equation}\label{eq:zonal}
 \langle Z_z,Z_w\rangle=\frac{Z_z(w)}{Z_z(z)},\qquad
 Z_z(z)\sim m^{d/2},\qquad
 |Z_z(x)|\lesssim\big(m^{-1}+\dist(x,\{z,-z\})\big)^{-d/2}.
\end{equation}
On each great circle $Z_z$ is a trigonometric polynomial of degree
at most $m$. Thus by Bernstein's inequality $Z_z(x)\gtrsim m^{d/2}$
on $\mathcal N_{c/m}(z)$ for a small fixed $c>0$, and
$\|Z_z\|_p\gtrsim m^{d/2-n/p}$.

Inside $\mathcal N_\delta(\{z,-z\})$ the integral of $|Z_z|^2$
is $O(\delta)$ by \eqref{eq:zonal}. For $\delta\le r\le1$ we have
$|2T\cap\mathcal N_r(\{z,-z\})|\lesssim\delta^d r$.
Summing over dyadic annuli about the poles therefore gives
\begin{equation}\label{eq:circle-pole}
 \int_{2T} |Z_z|^2\,dV
 \lesssim \delta+\delta^d\int_\delta^1 r^{-d}\,dr
 \lesssim
 \begin{cases}
 \delta,&d\ge2,\\
 \delta\log m,&d=1.
 \end{cases}
\end{equation}
Conversely, \eqref{eq:sup} at $z$ with $2r=\delta$ gives
$\|Z_z\|_{L^2(\mathcal N_\delta(z))}\gtrsim\delta^{1/2}$. Thus
$\sup_T\|Z_z\|_{L^2(T)}=m^{-1/4+o(1)}$, proving the middle inequality
in \eqref{eq:faces}. When $d=1$ this also proves the last inequality
since $\|Z_z\|_p\gtrsim1$.

For $n\ge3$ the choice $w=|Z_z|^{4/n}$ also shows that $r=n/2$
is sharp in \eqref{eq:mt-intro}.
For $1\le r<n/2$ we have $1<2dr/n<n$, so the same annular sum
with exponent $2dr/n$ in place of $d$ gives
$\int_T w^r\,dV\lesssim_r\delta^{n-2dr/n}$.
Hence \eqref{eq:mt-intro} would imply
\[
 \lambda^{1-2/n}\lesssim\|Z_z\|_{p_{\mathrm{KN}}}^{p_{\mathrm{KN}}}
 \lesssim_{\e,r}\lambda^{d/n-1/(2r)+\e},
\]
which is impossible for $\e<1/(2r)-1/n$.

To obtain the first inequality in \eqref{eq:faces} we add to $Z_z$
a real $L^2$-normalized highest weight harmonic
$H(x)=c_m\operatorname{Re}[(x_1+ix_2)^m]$. We have
$\|H\|_\infty\sim m^{d/4}$ and $\sup_T\|H\|_{L^2(T)}\sim1$
\cite{SoggeConcentration}. Thus for $F=H+Z_z$,
\[
 \|F\|_2\sim\sup_T\|F\|_{L^2(T)}\sim1,\qquad
 |F|\gtrsim m^{d/2}\quad\text{on }\mathcal N_{c/m}(z),
\]
since $\sup_T\|Z_z\|_{L^2(T)}=o(1)$ and $\|H\|_\infty=o(m^{d/2})$.
By H\"older on a tube carrying a fixed fraction of the mass and
integration over the ball,
\[
 \|F\|_p\gtrsim\max\{m^{(d/4)(1-2/p)},m^{d/2-n/p}\}=m^{\sigma(p)}.
\]

\smallskip\noindent\phantomsection\label{sec:many-poles}\emph{Several poles.}
It remains to attain the last bound in \eqref{eq:faces} for $d\ge2$.
A single pole contributes $\sim\delta$ to the squared $L^2$ norm
on a tube through it. To reduce this contribution to $\delta^d$,
we distribute the mass equally among $L$ poles with $\delta/L\sim\delta^d$.
Let
\[
 L=\lfloor\delta^{1-d}\rfloor,\qquad
 F=L^{-1/2}\sum_{j=1}^L a_j Z_{z_j},\qquad a_j\in\{-1,1\}.
\]
Take the poles in a fixed closed ball of radius $1/10$ with mutual
distances at least $s=c_0L^{-1/n}$ for a small $c_0>0$.
By packing, each $z_i$ has at most $O(Lr^n)$ other poles within
distance $r$. Since $m^{-1}=o(s)$, for $x\in\mathcal N_{c/m}(z_i)$
we obtain by \eqref{eq:zonal} and dyadic summation
\[
 \sum_{j\ne i}|Z_{z_j}(x)|
 \lesssim \sum_{j\ne i}\dist(z_i,z_j)^{-d/2}
 \lesssim L\sum_{k\ge0}2^{-k(n-d/2)}
 \lesssim L=o(m^{d/2}).
\]
Taking $x=z_i$ and using \eqref{eq:zonal} gives
$\|F\|_2^2=1+O(Lm^{-d/2})$. On the $L$ disjoint balls
$\mathcal N_{c/m}(z_i)$ we have $|F|\gtrsim m^{d/2}L^{-1/2}$ for any
choice of signs. Consequently,
\begin{equation}\label{eq:last-face}
 \|F\|_p\gtrsim m^{d/2-n/p}L^{1/p-1/2}
 \sim m^{n/4-(n+2)/(2p)}.
\end{equation}

We choose the poles and signs successively to control all the tubes.
Discretizing initial points and directions at scale $c\delta$,
we obtain a family $\mathcal T$ of $O(m^C)$ tubes such that every
tube lies in $2T$ for some $T\in\mathcal T$. For a partial sum $S$
before normalization put
\[
 \Phi(S)=\sum_{T\in\mathcal T}
 \cosh\big(\delta^{-1/2}\|S\|_{L^2(2T)}\big).
\]
A polynomial bound on $\Phi$ controls all the tube norms with a
logarithmic loss. Starting with $S=0$, we minimize $\Phi(S+aZ_z)$
over $a=\pm1$ and poles $z$ in the fixed ball outside the open
$s$-balls about the preceding poles. The excluded volume is
$O(Ls^n)=O(c_0^n)$, so the admissible set is compact and has volume
bounded below.

For vectors $u,v$ in a real Hilbert space,
\[
 \tfrac12\big(\cosh\|u+v\|+\cosh\|u-v\|\big)
 \le \cosh\|u\|\cosh\|v\|.
\]
Since $t\mapsto\cosh\sqrt t$ is convex by its power series, the
left side is maximal for fixed norms when $u,v$ are collinear,
in which case equality holds. By \eqref{eq:circle-pole},
$\cosh(\delta^{-1/2}\|Z_z\|_{L^2(2T)})\le
1+C\delta^{-1}\|Z_z\|_{L^2(2T)}^2$, and by rotation invariance
$\int_{S^n}\|Z_z\|_{L^2(2T)}^2\,dV(z)=|2T|\lesssim\delta^d$.
Averaging over both signs and all admissible poles gives
\[
 \min_{a,z}\Phi(S+aZ_z)\le(1+C\delta^{d-1})\Phi(S).
\]
Since $L\delta^{d-1}\le1$, after $L$ choices we have
$\Phi(\sqrt L\,F)\lesssim\#\mathcal T$. Thus
\[
 \sup_T\|F\|_{L^2(T)}
 \le\max_{T'\in\mathcal T}\|F\|_{L^2(2T')}
 \lesssim(\delta/L)^{1/2}\log m .
\]
Together with \eqref{eq:average} this gives
$\sup_T\|F\|_{L^2(T)}=m^{-d/4+o(1)}$.
By \eqref{eq:last-face} and $\|F\|_p\gtrsim\|F\|_2\sim1$ we obtain
the last inequality in \eqref{eq:faces}.

\smallskip\noindent\phantomsection\label{sec:joint}\emph{Joint sharpness.}
The ratio of two bounds in \eqref{eq:family} is monotone in
the tube norm. Thus one implies the other by \eqref{eq:average}
if and only if its exponents $\alpha$ and $\alpha-d\beta/4$ at
the two extreme rates are both no larger.

\noindent\textup{(i)} If $p\le p_{\mathrm{KN}}$ or $n=2$, the pair
$(\sigma(p),\beta(p))$ attains equality in both the first and the
last inequalities in \eqref{eq:faces}. It therefore minimizes both
powers. In particular, $\beta\le\beta(p)$ at $\alpha=\sigma(p)$.

\noindent\textup{(ii)} Suppose $p>p_{\mathrm{KN}}$ and $n\ge3$.
Since $\sigma(p)-\beta(p)/4=d/2-n/p$, the middle inequality in
\eqref{eq:faces} gives $\beta\le\beta(p)$ at $\alpha=\sigma(p)$
and the least possible $\alpha$ for $\beta(p)\le\beta\le1-2/p$.
Along \eqref{eq:lower}, $\alpha$ increases strictly with $\beta$ and
$\alpha-d\beta/4$ decreases strictly, so no estimate implies another.
For $\beta<\beta(p)$ the first inequality in \eqref{eq:faces} bounds
both powers below by their values at the left endpoint.
For $\beta>1-2/p$ the last inequality does the same at the right
endpoint, where $\alpha-d\beta/4=n/4-(n+2)/(2p)$.
\end{proof}

The estimates with $\beta=1-2/p$ give, for $2\le p\le\infty$,
\[
 \|e_\lambda\|_{\KN{\lambda}}\le\lambda^{o(1)}\|e_\lambda\|_2
 \quad\Longrightarrow\quad
 \|e_\lambda\|_p\le
 \lambda^{(\frac n4-\frac{n+2}{2p})_++o(1)}\|e_\lambda\|_2 .
\]
The sums in \eqref{eq:last-face} for $n\ge3$ and a single zonal harmonic
for $n=2$ attain this exponent up to $o(1)$. Thus $p_{\mathrm{KN}}$
is the largest $p$ for which this hypothesis implies
$\|e_\lambda\|_p\le\lambda^{o(1)}\|e_\lambda\|_2$ on every closed
$n$-manifold.

\begingroup
\linespread{.975}\selectfont

\endgroup
\end{document}